\documentclass[11pt]{article}
\usepackage{amsmath,amssymb,amsthm}
\usepackage{dsfont}
\usepackage{tikz}
\usetikzlibrary{arrows.meta,shapes.geometric,decorations.markings}
\tikzset{tipboundary/.style={dash pattern=on 3pt off 2pt},
  partboundary/.style={draw=black!65,fill=black!6,line width=.55pt,
    dash pattern=on 3pt off 2pt},
  rootboundary/.style={draw=black,line width=1.2pt},
  agreement/.style={circle,draw=black,fill=white,line width=.9pt,minimum size=5.5pt,inner sep=0pt}}
\newtheorem{lemma}{Lemma}[section]
\newtheorem{theorem}[lemma]{Theorem}
\newtheorem{corollary}[lemma]{Corollary}
\theoremstyle{definition}
\newtheorem{definition}[lemma]{Definition}
\newtheorem*{invariant}{Radical Invariant}
\theoremstyle{remark}
\newtheorem{remark}[lemma]{Remark}
\theoremstyle{plain}
\usepackage[margin=1in]{geometry}
\usepackage[colorlinks=true,citecolor=blue,urlcolor=blue,linkcolor=black]{hyperref}

\title{Orthogonal Euler Tours in 4-Regular Digraphs:\\
A Min--Max Theorem and a Combinatorial Algorithm}
\author{Maxim Babenko\\
Higher School of Economics, Moscow, Russia\\
Yandex School of Data Analysis, Moscow, Russia}
\date{}

\providecommand{\coloneqq}{\mathrel{{\mathop:}\mkern-1.2mu{=}}}

\DeclareMathOperator{\rad}{rad}
\newcommand{\RadicalInvariant}{\hyperref[eq:radical-invariant]{Radical Invariant}}

\begin{document}
\maketitle
\vspace{-\baselineskip}
\begin{abstract}
Let $G$ be a nonempty connected digraph with indegree and outdegree
two at every node. Let $A(T_1,T_2)$ be the set of nodes where two
Euler tours $T_1,T_2$ \emph{agree}, that is, pair the incoming and
outgoing arcs in the same way. The tours are \emph{orthogonal} if
$A(T_1,T_2)=\varnothing$. A \emph{head switch} exchanges the heads of
two arcs. Write $G_\sigma$ for the digraph obtained by a sequence
$\sigma$ of $|\sigma|$ head switches and $\operatorname{odd}(H)$ for
the number of odd-order components of $H$, ignoring arc directions.
For $\delta(G)\coloneqq \min_{T_1,T_2}|A(T_1,T_2)|$ we prove the min--max formula
\[
  \delta(G)
  =\max_\sigma\bigl\{3\operatorname{odd}(G_\sigma)-2|\sigma|-2\bigr\}.
\]
Thus two orthogonal Euler tours fail to exist exactly when some $\sigma$
satisfies $3\operatorname{odd}(G_\sigma)>2|\sigma|+2$.
This provides the graph-theoretic criterion sought by Geelen, Iwata,
and Murota. We also give a direct polynomial-time combinatorial algorithm
constructing an optimal pair of tours and a sequence attaining the maximum.
\end{abstract}

\section{Introduction}\label{sec:introduction}

Let $G$ be a nonempty connected digraph with indegree and outdegree
two at each node. We allow loops and parallel arcs. Connectivity
ignores arc directions. An Euler tour pairs each incoming arc with
the arc it traverses next. Two Euler tours $T_1,T_2$ \emph{agree}
where their pairings coincide. Write $A(T_1,T_2)$ for their
\emph{agreement set} and $\delta(G)\coloneqq \min_{T_1,T_2}|A(T_1,T_2)|$,
allowing $T_1=T_2$. The tours are \emph{orthogonal}, or
\emph{compatible}, if their agreement set is empty.

When does $G$ admit two orthogonal Euler tours? Our min--max formula
provides the graph-theoretic criterion sought by Geelen, Iwata,
and Murota~\cite[Section~4.3]{GIM2003}. We minimize agreement by growing a forest and contracting
sets of nodes as in Edmonds' augmenting path algorithm~\cite{Edmonds1965}.
The search, the reconstruction of the switching sets and the construction
of the optimality certificate are entirely combinatorial. We use linear
algebra over $\mathbb F_2$ only in the proofs of correctness.

\phantomsection\label{not:head-switch}%
A \emph{head switch} replaces distinct arcs $(u,v),(x,y)$ by $(u,y),(x,v)$.
Write $G_\sigma$ for the result of a sequence $\sigma$ of $|\sigma|$
head switches and $\operatorname{odd}(H)$ for the number of odd-order
components of $H$.

\begin{samepage}
\begin{theorem}\label{thm:main}
For every nonempty connected digraph $G$ with indegree and outdegree two,
\begin{equation}\label{eq:directed-minmax}
  \delta(G)
  =\max_\sigma\bigl\{3\operatorname{odd}(G_\sigma)-2|\sigma|-2\bigr\}.
\end{equation}
In particular, $G$ admits two compatible Euler tours if and only if
$3\operatorname{odd}(G_\sigma)\le 2|\sigma|+2$ for every $\sigma$.
A polynomial-time combinatorial algorithm finds optimal tours and
a sequence attaining the maximum.
\end{theorem}
\end{samepage}

Starting with two copies of one Euler tour, we repeatedly search for two agreements to remove
(Sections~\ref{sec:algorithm}--\ref{sec:augmentation}).
The last search yields head switches proving optimality
(Section~\ref{sec:exhaustion}).

\subsection{Related work}\label{subsec:related-work}

Bouchet~\cite{Bouchet1995} asked how to decide whether two orthogonal
Euler tours exist. Geelen, Iwata, and Murota~\cite[Section~4.3]{GIM2003}
solved the problem in polynomial time by reduction to linear delta-matroid parity.
They use augmenting paths and blossoms in a linear representation of the delta-matroid.

Koana and Wahlstr\"om~\cite{KW2025} later gave faster algorithms for linear
delta-matroid parity using randomized algebraic methods.
Their result provides neither a purely combinatorial algorithm nor a
graph-theoretic min--max formula for compatible Euler tours.

Fix a reference tour. The sets of nodes where Euler tours disagree with
it form the feasible sets of the Eulerian delta-matroid of $G$. Its diameter,
the maximum size of the symmetric difference of two feasible sets, is
$|V(G)|-\delta(G)$. Geelen and Iwata's min--max formula for the diameter
of a linear delta-matroid~\cite[Theorem~8.4]{GI2005} counts odd components
after extending the delta-matroid and contracting the new elements.
Formula~\eqref{eq:directed-minmax} uses head switches in $G$ itself.

Andersen, Bouchet, and Jackson~\cite[Problem~3]{ABJ1996} asked whether
a necessary condition for two orthogonal directed Euler tours is also
sufficient. Their condition counts odd components after splitting nodes
and then splitting along two-edge cuts. Wang and Yan~\cite[Theorem~6]{WY2026}
showed that $\delta(G)$ can be arbitrarily large even when this
condition holds.

Their counterexamples illustrate what head switches detect. For each
odd integer $r\ge 3$, they construct a digraph $G$ satisfying this
condition with $\delta(G)=r-1$. Its nodes admit a partition into $r+1$
sets of odd size, each inducing a connected subdigraph. Contracting
these sets and deleting loops gives a bidirected cycle. For each pair
of consecutive sets, exchange the heads of the two arcs between them.
The resulting $r+1$ components all have odd order, so
\eqref{eq:directed-minmax} gives the sharp bound
\[
  \delta(G)\ge 3(r+1)-2(r+1)-2=r-1.
\]

Chen~\cite[Theorem~3]{Chen2026} expressed the maximum orientable genus
of an Eulerian digraph in terms of pairs of Euler tours. For our digraphs his formula gives $(|V(G)|-\delta(G))/2$.
He asks for a formula in terms of cuts
or components of subdigraphs~\cite[Problem~2]{Chen2026}.

\emph{The undirected case.} In a $4$-regular graph, an Euler tour pairs
the edges at each node. Two tours are orthogonal if their pairings
differ everywhere. Every connected loopless graph $H$ of this kind admits
two orthogonal tours by Kotzig's theorem~\cite{Kotzig1968}. Each node admits
three pairings, so one can ask for three pairwise orthogonal tours.

For a triple of tours, let $r_v$ count the distinct
pairings used at $v$. Let $\delta_3(H)$ be the minimum of
$\sum_{v\in V(H)}(3-r_v)$ over all triples.
For a set $S$ of pairings at distinct nodes, form $H\mathbin{\|}S$
by splitting each chosen node into two degree-two nodes according
to its pairing. Let $\kappa$ count connected components.

\begin{theorem}[Bouchet~\cite{Bouchet1993}]\label{thm:undirected-minmax}
For every connected loopless undirected $4$-regular graph $H$,
\begin{equation}\label{eq:undirected-minmax}
  \delta_3(H)
  =\max_S\bigl\{3\kappa(H\mathbin{\|}S)-2|S|-3\bigr\}.
\end{equation}
In particular, $H$ has no three pairwise compatible Euler tours if and
only if some $S$ satisfies ${3\kappa(H\mathbin{\|}S)>2|S|+3}$.
\end{theorem}

The last assertion is the obstruction form of Jackson's
characterization~\cite{Jackson1991}. Bouchet also gave a polynomial-time
combinatorial algorithm using isotropic systems. For two directed tours,
\eqref{eq:directed-minmax} replaces vertex splitting by head switches
and counts only odd components.

\section{Preliminaries}

We give elementary proofs of the facts we need about transition systems,
head switches and interlacement graphs. Figure~\ref{fig:notation} lists the main terms and notation.

\begin{figure}[p]
\centering
\pdfbookmark[2]{Notation and terminology}{notation}
\small
\hypersetup{linkcolor=blue}
\renewcommand{\arraystretch}{0.82}
\setlength{\abovecaptionskip}{5pt}
\newcommand{\notationrow}[3]{#1 & #2 & \pageref{#3}\\}
\begin{tabular*}{\linewidth}{@{\extracolsep{\fill}}llr@{}}
\hline
\textbf{Notation} & \textbf{Meaning} & \textbf{Page}\\[2pt]
\hline
\notationrow{$\mathds{1}(X)$}{Indicator vector of $X$}{not:indicator}
\notationrow{$\mathds{1}(X^c)$}{Indicator of $X$ in color $c$ and zero in the other color}{not:color-indicator}
\notationrow{$A$}{Agreement set of $T_0,T_1$}{subsec:two-tour-matrices}
\notationrow{$A(T_1,T_2)$}{Nodes at which the two tours use the same pairing}{sec:introduction}
\notationrow{$\bar c$}{The color $1-c$ opposite to $c$}{not:opposite-color}
\notationrow{$\mathcal C_i,\ \mathcal T_i$}{Contact and tip spaces after $i$ tipset operations}{def:contact-spaces}
\notationrow{$c(T)$}{Number of circuits in $T$}{def:transition-system}
\notationrow{$c(\phi)$}{Color of the nonempty tipset of a reached non-root fragment $\phi$}{not:growth-rank}
\notationrow{$D$}{Disagreement set $V-A$ of $T_0,T_1$}{subsec:two-tour-matrices}
$\operatorname{even}(G),\ \operatorname{odd}(G)$
  & Numbers of components of even and odd order, respectively
  & \pageref{not:even-count}, \pageref{not:head-switch}\\
\notationrow{$G_\sigma,\ |\sigma|$}{Digraph after the head switches in $\sigma$, and their number}{not:head-switch}
\notationrow{$g(\phi)$}{Growth level of a reached fragment $\phi$}{not:growth-rank}
\notationrow{$\mathcal I_c$}{Interlacement graph of $T_c$}{subsec:two-tour-matrices}
\notationrow{$\mathcal I(T)$}{Graph joining nodes whose occurrences alternate along $T$}{not:interlacement}
\notationrow{$\ell(S^c)$}{Contact level of the colored set $S^c$}{not:rank}
\notationrow{$\ell(x)$}{Least $i$ with $x\in\mathcal C_i$, or $\infty$ if none exists}{not:vector-level}
\notationrow{$M_c$}{Adjacency matrix of $\mathcal I_c$ over $\mathbb F_2$}{subsec:two-tour-matrices}
\notationrow{$N_H^{\mathrm{odd}}(S)$}{Nodes with an odd number of neighbors in $S$}{not:parity-neighborhoods}
\notationrow{$P_j,\ \pi_j$}{Probe of level $j$ and its indicator vector}{def:representative}
\notationrow{$q_k$}{Nonzero vector in the radical of $\mathcal Y_k$}{eq:radical-invariant}
\notationrow{$\rad\mathcal L$}{Radical of $\Omega$ restricted to $\mathcal L$}{def:radical}
\notationrow{$S^c$}{Colored set $(S,c)$, where $S\subseteq V$ and $c\in\{0,1\}$}{def:set-color}
\notationrow{$T_0,\ T_1$}{The red and blue Euler tours, respectively}{subsec:two-tour-matrices}
\notationrow{$T*X$}{$T$ with the pairing changed at every node of $X$}{def:transition-system}
\notationrow{$T_\sigma$}{Transition system induced by $T$ after the head switches in $\sigma$}{not:induced-system}
\notationrow{$T_\phi^c$}{Tipset of color $c$ in fragment $\phi$}{def:fragment}
\notationrow{$\mathcal V$}{Ambient space $\mathbb F_2^V\oplus\mathbb F_2^V$ with one copy for each color}{subsec:contact-spaces}
\notationrow{$\mathcal V(Y)$}{Switching space of the pair of sets $Y=(Y^0,Y^1)$}{not:switching-space}
\notationrow{$V_\phi$}{Set of original nodes in fragment $\phi$}{def:fragment}
\notationrow{$X_0,\ X_1$}{Switching sets that remove two agreements and preserve both tours}{not:switching-sets}
\notationrow{$Y_k$}{Partial augmentation for contact level $k$}{subsec:partial-augmentations}
\notationrow{$\mathcal Y_k,\ \mathcal R_k$}{Switching space $\mathcal V(Y_k)$ and restricted switching space $\mathcal Y_k\cap\mathcal C_k$}{not:partial-spaces}
\notationrow{$\mathcal Y'_j,\ \mathcal R'_j$}{At a contraction, the spaces for $Y_j$ with $Y_b$ removed}{lem:remove-prefix}
\noalign{\vskip 1pt}
\notationrow{$\mathcal Z(G)$}{Space of binary circulations on $G$}{def:circulation}
\notationrow{$\delta(G)$}{Minimum size of the agreement set of two Euler tours}{sec:introduction}
\notationrow{$\Delta_T$}{Difference map taking a circulation to its node marking along $T$}{def:difference-map}
\notationrow{$\varepsilon_v^c$}{Unit vector at node $v$ in color $c$}{not:switching-space}
\notationrow{$\phi$}{Fragment $(V_\phi,T_\phi^0,T_\phi^1)$}{def:fragment}
\notationrow{$\Omega$}{Alternating form given by $M_0,M_1$}{subsec:counting-circuits}
\hline
\noalign{\vskip 2pt}
\textbf{Terminology} & \textbf{Meaning} & \textbf{Page}\\[2pt]
\hline
\notationrow{\emph{Admissible marking}}{Marks an even number of tips of its color in each reached fragment}{not:admissible-marking}
\notationrow{\emph{Contact level} $\ell(S^c)$}{Least $i$ such that after $i$ tipset operations, $|S\cap P|$ is even}{not:rank}
 & for every tipset $P$ of color $c$ then present, or $\infty$ if no such $i$ exists & \\
\notationrow{\emph{Contact set}}{In a reached fragment, a nonempty $S\subseteq V_\phi$ with $|S\cap T_\phi^c|$ even}{def:contact-set}
 & In an unreached fragment, its singleton in either color & \\
\notationrow{\emph{Eligible connection}}{Joins contact sets of color $c$ with odd adjacency in $\mathcal I_c$}{def:eligible-connection}
 & in distinct fragments, at least one reached & \\
\notationrow{\emph{Forest connection}}{Odd adjacency in $\mathcal I_c$ between a parent contact set and a child tip}{def:forest-connection}
\notationrow{\emph{Full contraction}}{Contracts the entire forest path between two fragments}{not:full}
\notationrow{\emph{Growth level} $g(\phi)$}{Zero at a root, otherwise the contact level used for growth}{not:growth-rank}
\notationrow{\emph{Head switch}}{Exchange of the heads of two arcs}{not:head-switch}
\notationrow{\emph{Kernel set}}{A set $S$ such that every node has an even number of neighbors in $S$}{not:kernel-set}
\notationrow{\emph{Odd adjacency}}{In $H$, an odd number of pairs $(u,v)\in S\times T$ satisfy $uv\in E(H)$}{def:odd-adjacency}
\notationrow{\emph{Odd and even parts}}{Nodesets of reached fragments and of components on unreached nodes}{subsec:parts-common-system}
\notationrow{\emph{Partial augmentation}}{A pair of switching sets removing one agreement}{subsec:partial-augmentations}
\notationrow{\emph{Partial contraction}}{Contracts the forest path except for the lowest common ancestor}{not:partial}
\notationrow{\emph{Probe}}{A fixed contact set of size one or two for a given level}{def:representative}
\notationrow{\emph{Radical Invariant}}{For each tipset operation $k$, $\rad\mathcal Y_k=\langle q_k\rangle$ and $\ell(q_k)=k$}{eq:radical-invariant}
\notationrow{\emph{Tipset operation}}{Dissolution of one tipset or union of two tipsets of the same color}{not:tipset-operation}
\notationrow{\emph{Transition system} $T$}{A pairing of incoming and outgoing arcs at each node}{def:transition-system}
\hline
\end{tabular*}
\caption{Notation and terminology. Page numbers link to the definitions.}
\label{fig:notation}
\end{figure}
\clearpage

\subsection{Transition systems and switches}

\begin{definition}[Transition systems and switches]\label{def:transition-system}
A \emph{transition system} $T$ pairs the incoming arcs with the
outgoing arcs at each node of $G$. Each pair gives a \emph{passage}
through that node. Following each arc by its paired successor decomposes
the arc set $E(G)$ into \emph{circuits}, that is, closed directed trails.
Write $c(T)$ for the number of these circuits.
Thus $c(T)=1$ if and only if $T$ is an Euler tour.
For $X\subseteq V(G)$, the \emph{switch at $X$} replaces the pairing
at each node of $X$ by the other possible pairing and leaves all other
pairings unchanged. Write $T*X$ for the resulting transition system.
\end{definition}

\begin{lemma}\label{lem:single-switch}
Let $T$ be a transition system of $G$ and $v\in V(G)$.
If both passages through $v$ belong to the same circuit of $T$,
switching at $v$ splits it in two and increases $c(T)$ by one.
Otherwise the switch joins two circuits and decreases $c(T)$ by one.
\end{lemma}
\begin{proof}
The switch exchanges the successors of the two arcs entering $v$.
Cutting one circuit after these arcs and exchanging the continuations
closes the two pieces separately. Cutting two circuits and exchanging
the continuations joins them.
\end{proof}

Write $X\triangle Y\coloneqq (X\setminus Y)\cup(Y\setminus X)$ for the
\emph{symmetric difference} of two sets. For $Y\subseteq X$ we
also write $X-Y$ for $X\setminus Y$.

\begin{lemma}\label{lem:two-tour-switching}
Let $T_0,T_1$ be transition systems on $G$, and let $D$ be the set
of nodes where they disagree. For $X_0,X_1\subseteq V(G)$, the systems
$T_0*X_0$ and $T_1*X_1$ disagree precisely on
$D\triangle X_0\triangle X_1$. In particular, they coincide if and
only if $X_0\triangle X_1=D$.
\end{lemma}
\begin{proof}
At a node the two pairings change from agreement to disagreement or
vice versa exactly when we switch there in just one system.
\end{proof}

\begin{lemma}\label{lem:agreement-circuits}
Writing $V\coloneqq V(G)$, we have
\[
  \delta(G)=\min_T\bigl\{c(T)+c(T*V)-2\bigr\},
\]
where the minimum ranges over all transition systems of $G$.
\end{lemma}
\begin{proof}
Choose Euler tours $T_1,T_2$ with agreement set $C$ of size $\delta(G)$.
By Lemma~\ref{lem:two-tour-switching}, $T_1*V=T_2*C$.
By Lemma~\ref{lem:single-switch},
\[
  c(T_1)+c(T_1*V)-2=c(T_2*C)-1\le |C|=\delta(G).
\]

Conversely, start with any $T$ and its \emph{complement} $T*V$.
As long as either system has several circuits, two of them meet
at a node by connectedness. Switch there to join them. After
$c(T)+c(T*V)-2$ switches we have two Euler tours. The systems
initially agreed nowhere and each switch creates at most one
agreement, giving the reverse inequality.
\end{proof}

\subsection{Head switches and weak duality}

We now bound the sum of the two circuit counts in
Lemma~\ref{lem:agreement-circuits} from below. Head switches may
disconnect $G$, so we first consider an arbitrary number of components.
\phantomsection\label{not:even-count}%
Recall that $\operatorname{odd}(H)$ counts the components of odd order.
Write $\operatorname{even}(H)$ for the number of components of even order.

\begin{lemma}\label{lem:odd-bound}
Let $H$ be a possibly disconnected digraph with indegree and outdegree
two at every node, and let $T$ be a transition system of $H$. Then
\[
  c(T)+c(T*V(H))\ge3\operatorname{odd}(H)+2\operatorname{even}(H).
\]
\end{lemma}
\begin{proof}
On an odd component the two circuit counts have opposite parity,
since each node switch changes the count by one
(Lemma~\ref{lem:single-switch}). Both counts are positive, so each
odd component contributes at least three and each even component at least two.
\end{proof}

\phantomsection\label{not:induced-system}%
A head switch $\sigma$ exchanges the heads of two distinct arcs $a,b$,
keeping their identities. From a transition system $T$ on $G$, obtain
the transition system $T_\sigma$ on $G_\sigma$ by exchanging the
successors of $a,b$ and keeping all other successors.

\begin{lemma}\label{lem:head-switch}
If the arcs $a,b$ of a head switch $\sigma$ lie on one circuit of $T$, the switch splits it
into two and $c(T_\sigma)=c(T)+1$. Otherwise it joins their circuits
and $c(T_\sigma)=c(T)-1$.
\end{lemma}
\begin{proof}
The argument of Lemma~\ref{lem:single-switch} applies to any two
arcs whose successors are exchanged.
\end{proof}

Put $V\coloneqq V(G)$. For a sequence $\sigma$ of head switches, repeat this
construction at each step. The pairings in $T$ and $T*V$ remain
complementary, so $(T*V)_\sigma=T_\sigma*V$.

\begin{lemma}[Weak duality]\label{lem:weak-duality}
For every finite sequence $\sigma$ of head switches on $G$,
\[
  \delta(G)\ge3\operatorname{odd}(G_\sigma)+2\operatorname{even}(G_\sigma)-2|\sigma|-2.
\]
\end{lemma}
\begin{proof}
Each head switch changes the sum of the two circuit counts by at
most two. Thus for any transition system $T$,
Lemmas~\ref{lem:head-switch} and~\ref{lem:odd-bound} give
\[
\begin{aligned}
  c(T)+c(T*V)
  &\ge c(T_\sigma)+c(T_\sigma*V)-2|\sigma|\\
  &\ge3\operatorname{odd}(G_\sigma)+2\operatorname{even}(G_\sigma)-2|\sigma|.
\end{aligned}
\]
Subtracting two from both sides and minimizing over $T$ gives the
claim by Lemma~\ref{lem:agreement-circuits}.
\end{proof}

Omitting the even components gives one inequality in Theorem~\ref{thm:main}.
Section~\ref{sec:exhaustion} constructs head switches attaining both bounds.

\subsection{Adjacency over \texorpdfstring{$\mathbb F_2$}{F2}}\label{subsec:adjacency}

To improve a pair of tours we need to know which switches preserve
an Euler tour. We will express this condition using adjacency in
a simple undirected graph.

Let $H$ be such a graph. The \emph{neighborhood} $N_H(v)$, or simply
$N(v)$, is the set of nodes adjacent to $v$ in $H$.
For $X\subseteq V(H)$, the \emph{induced subgraph} $H[X]$ has nodeset
$X$ and its edges are those of $H$ with both ends in $X$.

The \emph{adjacency matrix} $M\coloneqq \operatorname{adj}(H)$ has rows and columns
indexed by $V(H)$, with $M_{uv}\coloneqq 1$ if $uv\in E(H)$ and $M_{uv}\coloneqq 0$
otherwise. It is symmetric with zero diagonal. We work over
$\mathbb F_2=\{0,1\}$, so all vector and matrix arithmetic is modulo two.

Write $x[X]$ for the restriction of a vector $x$ to $X$ and $M[X,Y]$
for the \emph{submatrix} of $M$ with rows in $X$ and columns in $Y$.
Write $M[X]\coloneqq M[X,X]$ for the \emph{principal submatrix} on $X$.
In particular, $\operatorname{adj}(H[X])=M[X]$.

\phantomsection\label{not:indicator}The \emph{indicator vector}
$\mathds{1}(S)$ of a set $S$ has entry $1$ on $S$ and $0$ elsewhere.
Addition of indicators corresponds to symmetric difference.
The \emph{dot product} $x\cdot y\coloneqq x^{\mathsf T}y=\sum_v x_vy_v$
gives the parity of intersection,
\[
  \mathds{1}(S)\cdot\mathds{1}(T)=|S\cap T|\pmod 2.
\]

\begin{definition}\label{def:odd-adjacency}
Two subsets $S,T$ of $V(H)$ have \emph{odd adjacency} if an odd
number of ordered pairs $(u,v)\in S\times T$ satisfy $uv\in E(H)$.
Otherwise, they have \emph{even adjacency}. The sets may overlap.
An edge inside $S\cap T$ is counted twice and cancels modulo two.
\end{definition}

\phantomsection\label{not:parity-neighborhoods}%
The \emph{odd neighborhood} $N_H^{\mathrm{odd}}(S)$ of $S\subseteq V(H)$
consists of the nodes with an odd number of neighbors in $S$.
For distinct nodes $u,v$,
\[
  N_H^{\mathrm{odd}}(\{u\})=N_H(u),\qquad
  N_H^{\mathrm{odd}}(\{u,v\})=N_H(u)\triangle N_H(v).
\]
Since $(Mx)_v=\sum_{u\in N(v)}x_u$, we have
\[
  M\mathds{1}(S)=\mathds{1}(N_H^{\mathrm{odd}}(S)),\qquad
  \mathds{1}(S)^{\mathsf T}M\mathds{1}(T)
  =|N_H^{\mathrm{odd}}(S)\cap T|\pmod 2.
\]
Thus $S$ and $T$ have odd adjacency exactly when
$\mathds{1}(S)^{\mathsf T}M\mathds{1}(T)=1$.

\phantomsection\label{not:kernel-set}%
A \emph{kernel set} of $H$ is a nodeset $S$ with
$\mathds{1}(S)\in\ker M$, or equivalently, $N_H^{\mathrm{odd}}(S)=\varnothing$.

\subsection{Interlacement graphs}\label{subsec:interlacement}

Record the tail of each arc of an Euler tour $T$ in traversal order.
This gives a \emph{cyclic word} whose letters are nodes of $G$.
We identify words that differ by a cyclic rotation. Each node occurs
twice, once for each outgoing arc.

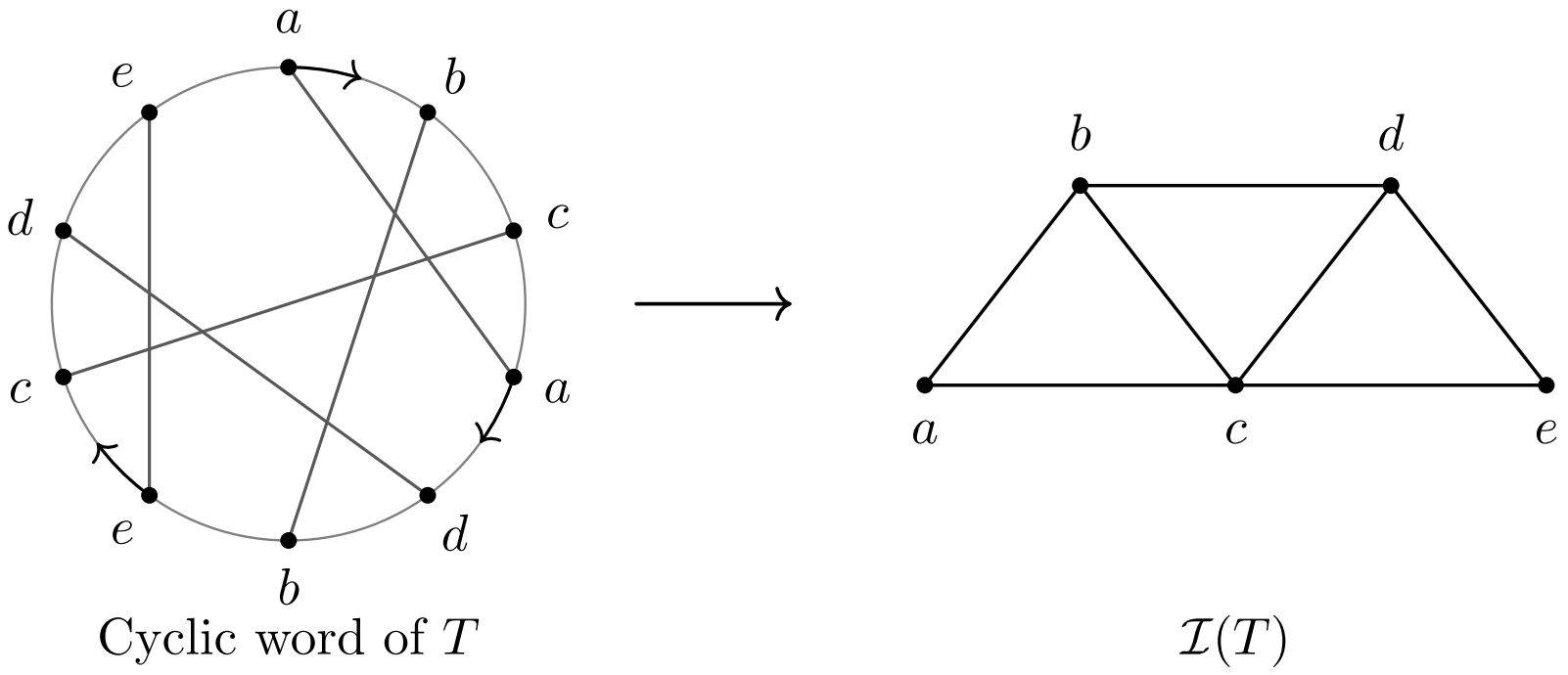
\begin{figure}[!htb]
\centering
\begin{tikzpicture}[line cap=round,line join=round,font=\small]
  \foreach \i/\letter in {0/a,1/b,2/c,3/a,4/d,5/b,6/e,7/c,8/d,9/e} {
    \coordinate (p\i) at ({90-36*\i}:1.6);
    \node at ({90-36*\i}:1.91) {$\letter$};
  }
  \draw[black!50,line width=.45pt] (0,0) circle[radius=1.6];
  \foreach \i/\j in {0/3,1/5,2/7,4/8,6/9}
    \draw[black!65,line width=.6pt] (p\i)--(p\j);
  \foreach \i in {0,...,9}
    \fill (p\i) circle[radius=1.6pt];
  \foreach \start/\finish in {88/72,-20/-36,-128/-144}
    \draw[->,line width=.6pt] (\start:1.6)
      arc[start angle=\start,end angle=\finish,radius=1.6];
  \node at (0,-2.28) {Cyclic word of $T$};
  \draw[->,line width=.7pt] (2.35,0)--(3.4,0);

  \coordinate (a) at (4.3,-.55);
  \coordinate (b) at (5.35,.8);
  \coordinate (c) at (6.4,-.55);
  \coordinate (d) at (7.45,.8);
  \coordinate (e) at (8.5,-.55);
  \draw[line width=.65pt]
    (a)--(b) (a)--(c) (b)--(c) (b)--(d)
    (c)--(d) (c)--(e) (d)--(e);
  \foreach \letter in {a,b,c,d,e}
    \fill (\letter) circle[radius=1.6pt];
  \foreach \letter in {a,c,e}
    \node[below=3pt] at (\letter) {$\letter$};
  \foreach \letter in {b,d}
    \node[above=3pt] at (\letter) {$\letter$};
  \node at (6.4,-2.28) {$\mathcal{I}(T)$};
\end{tikzpicture}
\caption{An Euler tour with cyclic word of nodes
$a\,b\,c\,a\,d\,b\,e\,c\,d\,e$ and its interlacement graph.
Chords join the two occurrences of each node. Crossing chords give
adjacent nodes in $\mathcal{I}(T)$.}
\label{fig:interlacement}
\end{figure}

Distinct nodes $u,v$ are \emph{interlaced} in $T$ if their occurrences
alternate in this word, appearing in the order
$u\cdots v\cdots u\cdots v$.
\phantomsection\label{not:interlacement}The \emph{interlacement graph}
$\mathcal I(T)$ is the simple undirected graph on $V(G)$ whose edges
join interlaced pairs of nodes (Figure~\ref{fig:interlacement}).

\begin{lemma}\label{lem:interlaced-switch}
Two distinct nodes $u,v$ are interlaced in an Euler tour $T$ if and
only if $T*\{u,v\}$ is an Euler tour.
\end{lemma}
\begin{proof}
The visits to $u$ divide $T$ into two trails. The switch at $u$
closes each trail into a separate circuit. By Lemma~\ref{lem:single-switch},
the switch at $v$ joins these circuits if and only if each contains
one visit to $v$, that is, if and only if $u$ and $v$ are interlaced.
\end{proof}

\subsection{Binary circulations and node markings}\label{subsec:markings}
\begingroup
\linespread{0.96}\selectfont
\setlength{\topsep}{4pt plus 1pt minus 2pt}
\setlength{\abovecaptionskip}{5pt}
\setlength{\abovedisplayskip}{5pt}\setlength{\belowdisplayskip}{5pt}
\setlength{\abovedisplayshortskip}{3pt}\setlength{\belowdisplayshortskip}{4pt}
\setlength{\intextsep}{7pt}

To count the circuits obtained by switching an Euler tour $T$,
we give each circuit a binary label. Following the original tour
$T$, we record the nodes at which the label changes.

\begin{definition}\label{def:circulation}
A \emph{binary circulation} on $G$ is a function $y\colon E(G)\to\mathbb F_2$
such that at each node the sum of the labels $y_e$ on incoming arcs
equals the sum on outgoing arcs. A loop contributes once to each sum.
Write $\mathcal Z(G)$ for the space of binary circulations on $G$.
\end{definition}

\filbreak
\begin{definition}\label{def:difference-map}
For a transition system $T$, define the \emph{difference map}
$\Delta_T\colon\mathcal Z(G)\to\mathbb F_2^{V(G)}$ as follows.
If $T$ pairs incoming arcs $a,b$ at $v$ with outgoing arcs $c,d$,
respectively, put
\[
  \Delta_T(y)_v\coloneqq y_a+y_c=y_b+y_d
  \quad\text{for all }y\in\mathcal Z(G).
\]
\end{definition}

Conservation at $v$ makes the two sums equal, and $\Delta_T$ is linear.

A \emph{node marking} is a vector $x\in\mathbb F_2^{V(G)}$. The
\emph{mark} of $v\in V(G)$ is $x_v$, and $v$ is \emph{marked} if
$x_v=1$. Thus $\Delta_T(y)$ marks the nodes where labels change
on both passages (Figure~\ref{fig:difference-map}). Where $T$ preserves
labels, the other pairing changes the label exactly when the two
passages carry different labels.

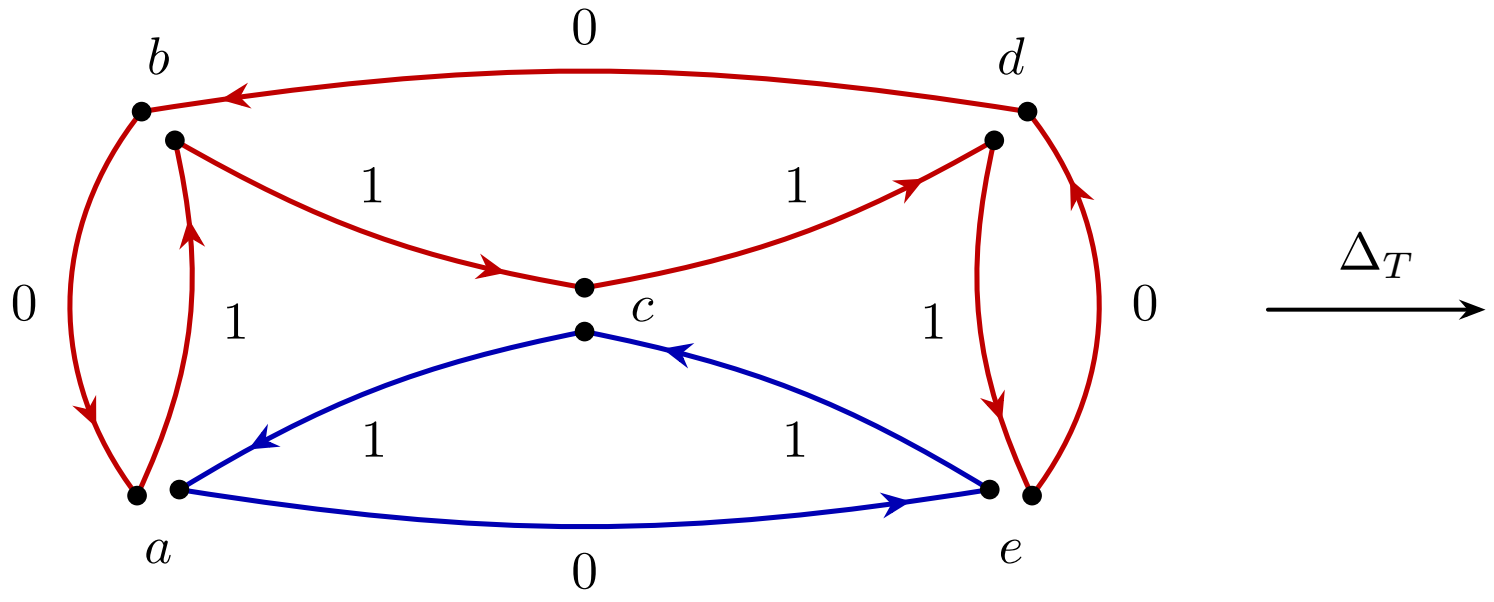
\begin{figure}[!htb]
\centering
\begin{tikzpicture}[font=\small,line cap=round,
  directed/.style={line width=.95pt,postaction={decorate},
    decoration={markings,mark=at position -15pt with
      {\arrow{Stealth[length=5.5pt,width=4.8pt]}}}},
  first/.style={draw=red!75!black,directed},
  second/.style={draw=blue!70!black,directed}]
  \coordinate (al) at (-2.96,-1.23);
  \coordinate (ar) at (-2.68,-1.19);
  \coordinate (bl) at (-2.93, 1.31);
  \coordinate (br) at (-2.71, 1.12);
  \coordinate (cu) at (0, .145);
  \coordinate (cv) at (0,-.145);
  \coordinate (dl) at ( 2.71, 1.12);
  \coordinate (dr) at ( 2.93, 1.31);
  \coordinate (el) at ( 2.68,-1.19);
  \coordinate (er) at ( 2.96,-1.23);

  \draw[first] (al) to[bend right=19] node[midway,right=2pt] {$1$} (br);
  \draw[first] (br) to[bend right=10] node[midway,above=2pt] {$1$} (cu);
  \draw[first] (cu) to[bend right=10] node[midway,above=2pt] {$1$} (dl);
  \draw[first] (dl) to[bend right=19] node[midway,left=2pt] {$1$} (er);
  \draw[first] (er) to[bend right=38] node[midway,right=2pt] {$0$} (dr);
  \draw[first] (dr) to[bend right=9] node[midway,above=1pt] {$0$} (bl);
  \draw[first] (bl) to[bend right=38] node[midway,left=2pt] {$0$} (al);
  \draw[second] (ar) to[bend right=9] node[midway,below=1pt] {$0$} (el);
  \draw[second] (el) to[bend right=10] node[midway,below=2pt] {$1$} (cv);
  \draw[second] (cv) to[bend right=10] node[midway,below=2pt] {$1$} (ar);

  \foreach \v in {al,ar,bl,br,cu,cv,dl,dr,el,er}
    \fill (\v) circle[radius=1.85pt];
  \node at (-2.82,-1.60) {$a$};
  \node at (-2.82, 1.68) {$b$};
  \node at (.38,0) {$c$};
  \node at ( 2.82, 1.68) {$d$};
  \node at ( 2.82,-1.60) {$e$};
  \draw[-{Stealth[length=5pt]},line width=.75pt] (4.52,0)--(5.96,0)
    node[midway,above=2pt] {$\Delta_T$};
  \node at (8.61,0) {\renewcommand{\arraystretch}{1.35}%
    $\begin{array}{c|ccccc}
       v & a & b & c & d & e\\ \hline
       x_v & 1 & 0 & 0 & 0 & 1
     \end{array}$};
\end{tikzpicture}
\caption{A circulation $y$ and its marking $x\coloneqq \Delta_T(y)$.
The two circuits of $T$ are drawn in red and blue.
The two dots at each node represent its two pairs of arcs.}
\label{fig:difference-map}
\end{figure}

\begin{lemma}\label{lem:circulation-kernel}
For every transition system $T$, we have $\dim\ker\Delta_T=c(T)$.
In particular, if $T$ is an Euler tour, then every node marking
has exactly two complementary preimages under $\Delta_T$.
\end{lemma}
\begin{proof}
A circulation lies in $\ker\Delta_T$ exactly when it is constant
on each circuit. The indicators of the arc sets of the circuits
therefore form a basis of $\ker\Delta_T$.

Now let $T$ be an Euler tour. Given a marking, choose the label on one
arc and follow $T$, changing the label at every visit to a marked node.
Each node occurs twice, so we return to the initial label. The labels
satisfy conservation because the two visits to each node give the
same change. The two initial labels give complementary circulations.
\end{proof}

\begin{corollary}\label{cor:circulation-dimension}
For connected $G$, $\dim\mathcal Z(G)=|V(G)|+1$.
\end{corollary}
\begin{proof}
Choose an Euler tour $T$ of $G$. By Lemma~\ref{lem:circulation-kernel},
$\Delta_T$ is onto $\mathbb F_2^{V(G)}$ and $\dim\ker\Delta_T=1$.
The claim follows by the rank--nullity theorem.
\end{proof}

\begin{lemma}\label{lem:switch-marking}
Let $T$ be an Euler tour of $G$, $X\subseteq V(G)$ and $Y\coloneqq V(G)-X$.
Order the nodes by $X,Y$ and let $I$ be the identity matrix on $Y$.
With $M\coloneqq \operatorname{adj}(\mathcal I(T))$, we have
\begin{equation}\label{eq:switch-marking}
  \Delta_{T*X}=
  \begin{pmatrix}
    M[X] & M[X,Y]\\
    0    & I
  \end{pmatrix}
  \Delta_T.
\end{equation}
\end{lemma}
In other words, for any $X\subseteq V(G)$ and any circulation $y$,
the marking $\Delta_{T*X}(y)$ is obtained from $x\coloneqq \Delta_T(y)$ by
replacing $x[X]$ with $(Mx)[X]$.

\begin{proof}
Fix a circulation $y$ and put $x\coloneqq \Delta_T(y)$. The marks on $Y$
are unchanged. For $v\in X$, follow $T$ from one
visit to $v$ to the next. The switch at $v$ pairs the last arc of
this trail with its first. The sum of their labels equals the sum of
the marks at all internal visits. Nodes visited twice cancel, and
those visited once are precisely the neighbors of $v$ in $\mathcal I(T)$.
The sum is therefore $\sum_{u\in N(v)}x_u=(Mx)_v$.
\end{proof}

The block matrix in~\eqref{eq:switch-marking} is the transpose of
Traldi's \emph{modified interlacement
matrix} for the Euler tour $T$ and the circuit partition given by
$T*X$~\cite{Traldi2014}.

\begin{lemma}[Cohn--Lempel equality~{\cite{CL1972}}]\label{lem:circuit-kernel}
For an Euler tour $T$ of $G$ and a nodeset $X\subseteq V(G)$,
\[
  c(T*X)=1+\dim\ker M[X],\qquad M\coloneqq\operatorname{adj}(\mathcal I(T)).
\]
\end{lemma}
\begin{proof}
For a circulation $y$ put $x\coloneqq\Delta_T(y)$. By~\eqref{eq:switch-marking},
\[
  y\in\ker\Delta_{T*X}
  \quad\Longleftrightarrow\quad
  x[V(G)-X]=0\quad\text{and}\quad x[X]\in\ker M[X].
\]
Each vector in $\ker M[X]$ extends by zeros to one such marking $x$.
By Lemma~\ref{lem:circulation-kernel}, each marking has exactly two
preimages under $\Delta_T$. Hence
$2^{c(T*X)}=|\ker\Delta_{T*X}|=2\,|\ker M[X]|=2^{1+\dim\ker M[X]}$.
\end{proof}

\begin{corollary}\label{cor:common-nodes}
Let $T$ be an Euler tour of $G$ and $X\subseteq V(G)$. If $T*X$ has
exactly two circuits, the nodes of $X$ common to both circuits form
the unique nonempty kernel set of $\mathcal I(T)[X]$.
\end{corollary}
\begin{proof}
Let $y$ be the indicator of the arcs of one circuit. Then
$\Delta_{T*X}(y)=0$. Along $T$ the label changes precisely at the common
nodes in $X$, where $T$ pairs arcs of different circuits. Both labels
occur, so $\Delta_T(y)[X]$ spans the kernel by the proof of
Lemma~\ref{lem:circuit-kernel}.
\end{proof}

\subsection{Tour-preserving switches}

A \emph{perfect matching} is a set of pairwise disjoint edges covering
all nodes. The graph with no nodes has one perfect matching, the empty matching.
The determinant of the empty matrix is one.

The next lemma is a consequence of the classical Pfaffian identity
for the determinant. For background see Lov\'asz and Plummer~\cite[Chapter~8]{LP1986}.
We give a direct counting proof.

\begin{lemma}\label{lem:det-matchings}
For a simple undirected graph $H$, $\det\operatorname{adj}(H)$ equals
the number of perfect matchings in $H$, modulo two.
\end{lemma}
\begin{proof}
In the determinant expansion, pair each permutation $\pi$ with
$\pi^{-1}$. By symmetry their terms cancel unless $\pi=\pi^{-1}$.
Fixed points give zero diagonal factors. The remaining nonzero terms
come from disjoint transpositions along edges of $H$, one term per
perfect matching.
\end{proof}

\begin{samepage}
Fix an Euler tour $T$. By Lemma~\ref{lem:interlaced-switch}, switching
at the ends of any edge of $\mathcal I(T)$ gives an Euler tour.
But the interlacement graph may change, so a second pair from the
original graph may split the new tour. Let $X$ consist of the nodes
switched an odd number of times. The following corollary shows how
to test the combined effect using just $\mathcal I(T)[X]$.

\begin{corollary}\label{cor:euler-switch}
For an Euler tour $T$ of $G$ and $X\subseteq V(G)$, the following are equivalent.
\begin{enumerate}
\setlength{\itemsep}{2pt}\setlength{\parsep}{0pt}\setlength{\topsep}{3pt}
\item $T*X$ is an Euler tour.
\item $\operatorname{adj}(\mathcal{I}(T)[X])$ is nonsingular.
\item $\mathcal{I}(T)[X]$ has an odd number of perfect matchings.
\end{enumerate}
\end{corollary}
\end{samepage}
\begin{proof}
Lemma~\ref{lem:circuit-kernel} gives $(1)\iff(2)$. Over $\mathbb F_2$
a matrix is nonsingular exactly when its determinant is one, so
Lemma~\ref{lem:det-matchings} gives $(2)\iff(3)$.
\end{proof}

A similar issue arises in matroid intersection. Each arc of the
exchange graph represents an exchange preserving independence in one
matroid. Choosing an
augmenting path without shortcuts, for example a shortest one,
ensures that the combined exchanges preserve independence in both
matroids. See Lawler~\cite{Lawler1975} and
Schrijver~\cite[Section~41.2]{Schrijver2003}.

\begin{remark}\label{rem:matrix-partition}
Corollary~\ref{cor:euler-switch} gives the matrix formulation used by
Geelen, Iwata, and Murota~\cite[Section~4.3]{GIM2003}.
Fix an Euler tour $T$, and put $V\coloneqq V(G)$ and
$M\coloneqq \operatorname{adj}(\mathcal{I}(T))$.
Every tour has the form $T*X$ for some $X\subseteq V$. The only
transition system that disagrees with $T*X$ everywhere is $T*(V-X)$.
Thus two orthogonal Euler tours exist exactly when both $M[X]$ and
$M[V-X]$ are nonsingular for some $X\subseteq V$.
This is the partition problem they solve through linear delta-matroid parity.
\end{remark}
\endgroup

\section{The search}\label{sec:algorithm}

\phantomsection\label{subsec:two-tour-matrices}%
The algorithm maintains two Euler tours, the \emph{red} tour $T_0$
and the \emph{blue} tour $T_1$. Put $V\coloneqq V(G)$. Write $A\coloneqq A(T_0,T_1)$
for their agreement set and $D\coloneqq V-A$ for their \emph{disagreement set}.
Each iteration aims to remove two nodes from $A$.
\phantomsection\label{not:opposite-color}%
For each color $c\in\{0,1\}$, write $\bar c\coloneqq 1-c$ for the opposite
color. The interlacement graph $\mathcal I_c\coloneqq \mathcal I(T_c)$ and
its edges have color $c$. Write $M_c\coloneqq \operatorname{adj}(\mathcal I_c)$.

\phantomsection\label{not:switching-sets}We seek \emph{switching sets}
$X_0,X_1\subseteq V$ and distinct $s_1,s_2\in A$ such that
\[
  X_0\triangle X_1=\{s_1,s_2\},\qquad
  T_0*X_0\text{ and }T_1*X_1\text{ are Euler tours}.
\]
By Lemma~\ref{lem:two-tour-switching}, the updated tours have agreement set
$A-\{s_1,s_2\}$.
By Corollary~\ref{cor:euler-switch}, the switches preserve both tours
exactly when $\det M_0[X_0]=\det M_1[X_1]=1$, or equivalently, when
$\mathcal I_0[X_0]$ and $\mathcal I_1[X_1]$ each have an odd number
of perfect matchings.

During a search the tours and their interlacement graphs stay fixed.
We start with one tree rooted at each \emph{agreement node}
$r\in A$. We repeatedly grow a tree, contract part of a tree or join two trees.
Joining two trees ends the search in a
\phantomsection\label{not:breakthrough}\emph{breakthrough}. We then construct
$X_0,X_1$ (Section~\ref{sec:augmentation}), update the tours and
start the next iteration. If the search cannot proceed, it is
\emph{exhausted}. We then construct a \emph{certificate of optimality},
a sequence $\sigma$ of head switches for which the expression maximized
in~\eqref{eq:directed-minmax} equals $|A|$ (Section~\ref{sec:exhaustion}).

Figure~\ref{fig:algorithm-pseudocode} outlines the algorithm.
Sections~\ref{subsec:fragments}--\ref{subsec:contractions} describe
the search operations. Section~\ref{subsec:search} specifies the search
strategy. Section~\ref{sec:search-properties} studies how this strategy
and the tipset restrictions affect adjacency between fragments.

\begin{figure}[!htbp]
\centering
\begin{minipage}{0.97\linewidth}
\small
\hrule
\medskip
\textbf{Input:} a connected digraph $G$ with indegree and outdegree two.\par
\textbf{Output:} an optimal pair of Euler tours and a certificate of optimality.
\begin{tabbing}
\hspace{1.2em}\=\hspace{1.2em}\=\hspace{1.2em}\=\kill
Find an Euler tour $T$ and set $T_0\coloneqq T$ and $T_1\coloneqq T$.\\
\textbf{loop}\\
\> Compute $\mathcal{I}_0,\mathcal{I}_1$ and $A\coloneqq A(T_0,T_1)$.\\
\> Run $\textsc{Search}(\mathcal{I}_0,\mathcal{I}_1,A)$ (Figure~\ref{fig:search-pseudocode}).\\
\> \textbf{if} it returns \textsc{Exhausted} \textbf{then}\\
\>\> Construct the certificate of optimality (Section~\ref{sec:exhaustion}).\\
\>\> \textbf{return} $T_0,T_1$ and the certificate.\\
\> \textbf{else} reconstruct $X_0,X_1$ from the data returned by $\textsc{Search}$ (Section~\ref{sec:augmentation}).\\
\>\> Set $T_0\coloneqq T_0*X_0$ and $T_1\coloneqq T_1*X_1$.
\end{tabbing}
\hrule
\end{minipage}
\caption{The overall algorithm. Each successful search removes two
agreement nodes while preserving both Euler tours.}
\label{fig:algorithm-pseudocode}
\end{figure}

\subsection{Fragments, eligible connections and contact levels}\label{subsec:fragments}

\emph{Fragments} generalize the blossoms of Edmonds' search.
We treat each contracted set of nodes as one fragment and each
remaining node as a singleton fragment. For each color, we record
restrictions on how the fragment can be joined to others.

\begin{definition}[Fragments]\label{def:fragment}
A fragment is an immutable tuple
\[
  \phi\coloneqq (V_\phi,T_\phi^0,T_\phi^1),
\]
where $V_\phi$ is a nonempty set of original nodes and
$T_\phi^0,T_\phi^1\subseteq V_\phi$ are its \emph{tipsets}.
Each member of $T_\phi^c$ is a \emph{tip} of color $c$.
The nodesets of the current fragments partition $V$.

A fragment is \emph{simple} if
$|V_\phi|=1$ and \emph{composite} otherwise. Each fragment is either
\emph{reached} or \emph{unreached}. A node is reached if its fragment
is reached.
\begin{enumerate}
\setlength{\itemsep}{2pt}\setlength{\parsep}{0pt}
\item An unreached fragment consists of a single node $v\in D$ with
$T_\phi^0=T_\phi^1=\{v\}$.
\item A fragment containing an agreement node is a \emph{root fragment}.
It is reached, contains exactly one agreement node and has both tipsets empty.
\item Every other reached fragment has exactly one nonempty tipset.
\end{enumerate}
\end{definition}

The \emph{search graph} has one node for each fragment. We define
adjacency below. The reached fragments form a \emph{search forest}
rooted at the root fragments, with edges directed from parent to child.
We identify each tree by the agreement node $r$ in its root fragment
and call $\{r\}$ its \emph{root singleton}. Initially all fragments
are simple and only the root fragments belong to the forest.

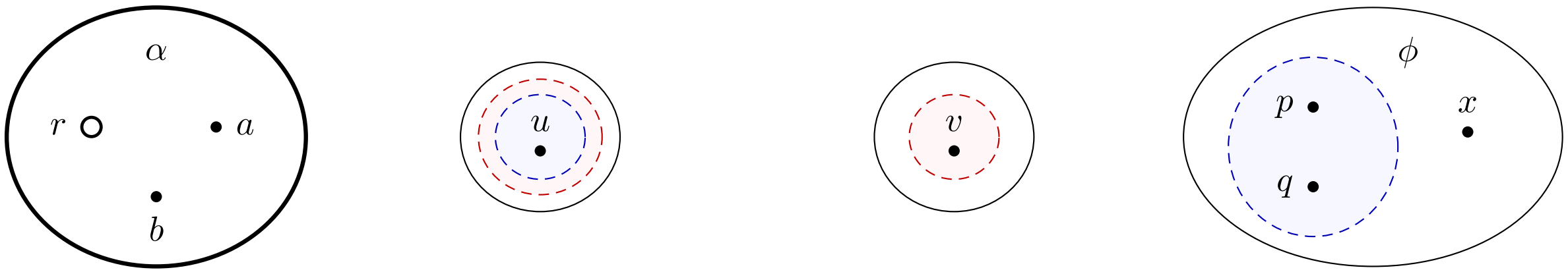
\begin{figure}[!htb]
\centering
\begin{tikzpicture}[font=\small,
  frag/.style={draw,ellipse,fill=white,inner sep=1pt},
  vertex/.style={circle,fill=black,minimum size=3.2pt,inner sep=0pt}]
  \node[frag,rootboundary,minimum width=30mm,minimum height=26mm] at (0,0) {};
  \node at (0,.85) {$\alpha$};
  \node[agreement,label={left:$r$}] at (-.65,.1) {};
  \node[vertex,label={right:$a$}] at (.6,.1) {};
  \node[vertex,label={below:$b$}] at (0,-.6) {};
  \node at (0,-1.7) {(a) Root fragment};

  \node[frag,minimum width=16mm,minimum height=15mm] at (3.85,0) {};
  \node[tipboundary,draw=red!75!black,fill=red!3,ellipse,
    minimum width=12.4mm,minimum height=11.6mm,inner sep=1pt] at (3.85,0) {};
  \node[tipboundary,draw=blue!70!black,fill=blue!3,ellipse,
    minimum width=9mm,minimum height=8.5mm,inner sep=1pt] at (3.85,0) {};
  \node[vertex,label={above:$u$}] at (3.85,-.14) {};
  \node at (3.85,-1.7) {(b) Simple, unreached};

  \node[frag,minimum width=16mm,minimum height=15mm] at (8,0) {};
  \node[tipboundary,draw=red!75!black,fill=red!3,ellipse,
    minimum width=9mm,minimum height=8.5mm,inner sep=1pt] at (8,0) {};
  \node[vertex,label={above:$v$}] at (8,-.14) {};
  \node at (8,-1.7) {(c) Simple, reached};

  \node[frag,minimum width=38mm,minimum height=26mm] at (12.2,0) {};
  \node at (12.55,.85) {$\phi$};
  \node[tipboundary,draw=blue!70!black,fill=blue!3,ellipse,
    minimum width=17mm,minimum height=18mm] at (11.6,-.1) {};
  \node[vertex,label={left:$p$}] at (11.6,.3) {};
  \node[vertex,label={left:$q$}] at (11.6,-.5) {};
  \node[vertex,label={above:$x$}] at (13.15,.05) {};
  \node at (12.2,-1.7) {(d) Composite fragment};
\end{tikzpicture}
\caption{Solid ovals enclose fragments. Root fragments have bold outlines
and no tips. Open circles mark agreement nodes and dots mark all other
nodes. Dashed colored ovals enclose tipsets, sometimes shown by name
alone. In (b), $u$ is a tip of both colors. In (c), $v$ is a red tip
only. In (d), $p,q$ are blue tips and $x$ lies outside the tipset.}
\label{fig:fragment-notation}
\end{figure}

Figure~\ref{fig:fragment-notation} shows how fragments and tipsets are drawn.
In all figures in this section, red and blue may be interchanged.

Tipsets generalize the role of a blossom's base. Each blossom in
Edmonds' search has one base. Section~\ref{subsec:contractions}
shows how to form a fragment with several tips.

\begin{definition}[Contact sets]\label{def:contact-set}
Let $\phi$ be a fragment and $\varnothing\ne S\subseteq V_\phi$.
If $\phi$ is reached, $S$ is a \emph{contact set} in color $c$ exactly
when $|S\cap T_\phi^c|$ is even.
If $\phi$ is unreached, $S$ is a contact set in both colors.
\end{definition}

\begin{definition}\label{def:set-color}
A \emph{colored set} is a pair $S^c\coloneqq(S,c)$ with $S\subseteq V$ and $c\in\{0,1\}$.
If $S$ is a contact set in color $c$, we also call $S^c$ a contact set.
\end{definition}

\begin{definition}[Eligible connections]\label{def:eligible-connection}
Let $\phi,\psi$ be distinct fragments, at least one of them reached.
An \emph{eligible connection} of color $c$ joins contact sets $A^c,B^c$,
one in each fragment, if and only if $A,B$ have odd adjacency in $\mathcal I_c$.
\end{definition}

Two fragments are adjacent in the search graph if an eligible
connection joins them.

For simple fragments the eligible connections are exactly the
interlacement edges permitted by an Edmonds-like alternating search.
Root fragments and unreached fragments allow either color.
A reached simple fragment with a red tip allows only blue, and one
with a blue tip allows only red. Two unreached fragments cannot be joined.

Composite fragments can allow either color. For example, a contact
set $S$ of a composite fragment in color $c$ can be joined to an
unreached singleton $\{v\}$ exactly when $v$ has an odd number of
neighbors in $S$ in $\mathcal I_c$.

\phantomsection\label{not:tipset-operation}%
\emph{Tipset operations.}
For a colored set $S^c$, when does $|S\cap P|$ first become even
for every tipset $P$ of color $c$? The search changes tipsets in two ways.
\begin{enumerate}
\setlength{\itemsep}{2pt}\setlength{\parsep}{0pt}\setlength{\topsep}{3pt}
\item A \emph{dissolution} makes a nonempty tipset empty.
\item A \emph{union} replaces two nonempty tipsets of the same color by their union.
\end{enumerate}
We number the tipset operations
$1,2,\ldots$ in one list for both colors. For this numbering we start
with singleton tipsets in both colors at every node. Initialization
dissolves both tipsets of each root, taking the roots in any order
and the two dissolutions at each root consecutively.

\begin{definition}[Contact level]\label{not:rank}
For $S\subseteq V$ and a color $c$, the \emph{contact level} $\ell(S^c)$ is the least $i\ge0$
such that, after the first $i$ tipset operations, $|S\cap P|$ is even
for every tipset $P$ of color $c$ then present. Until this condition
holds, put $\ell(S^c)\coloneqq\infty$.
\end{definition}

We often shorten \emph{contact level} to \emph{level}.
Both tipset operations preserve the parity condition, so finite levels never change.
Only the empty set has contact level zero. If $\ell(S^c)=i$ with $0<i<\infty$,
then tipset operation $i$ has color $c$, since the tipsets of color $c$ must have changed.

If $\phi$ is reached, a set $S\subseteq V_\phi$ is a contact set in
color $c$ if and only if $0<\ell(S^c)<\infty$. If $\phi$ is unreached
and $V_\phi=\{v\}$, then $\{v\}$ is a contact set in both colors,
although $\ell(\{v\}^0)=\ell(\{v\}^1)=\infty$.

Section~\ref{subsec:contact-spaces} interprets contact levels using two flags of subspaces.

\subsection{Growth}\label{subsec:growth}

A growth step adds one child to the search forest.
Suppose the search strategy (Section~\ref{subsec:search})
selects an eligible connection from a contact set $S^c$ of a reached
fragment $\phi$ to an unreached singleton $\{v\}$. Replace the latter fragment by
a new child $\psi$ of $\phi$
on $\{v\}$, dissolving its tipset of color $\bar c$. Thus
\[
  V_\psi\coloneqq\{v\},\qquad T_\psi^c\coloneqq\{v\},\qquad
  T_\psi^{\bar c}\coloneqq\varnothing.
\]
Each reached fragment $\xi$ has a \phantomsection\label{not:growth-rank}\emph{growth level} $g(\xi)$.
For a root fragment $\xi$ put $g(\xi)\coloneqq 0$. Every other reached fragment
$\xi$ also has a \emph{color} $c(\xi)$, the color of its nonempty tipset.
For the new child $\psi$ put $g(\psi)\coloneqq\ell(S^c)$ and $c(\psi)\coloneqq c$.
Since $\phi$ is reached, $0<g(\psi)<\infty$. The dissolution gives
$\{v\}$ a new contact level $\ell(\{v\}^{\bar c})>g(\psi)$.
A forest edge has the color of its child.

\begin{definition}\label{def:forest-connection}
Let $\phi$ be the parent of $\psi$, $c\coloneqq c(\psi)$ and $v\in T_\psi^c$.
A \emph{forest connection} of color $c$ joins a contact set $H$ of
$\phi$ in color $c$ to $\{v\}$ exactly when they have odd adjacency in $\mathcal I_c$.
\end{definition}

The connection from $S$ to $\{v\}$ is now a forest connection.
It ceases to be eligible because $\{v\}$ contains one tip of color $c$
in the reached fragment $\psi$.

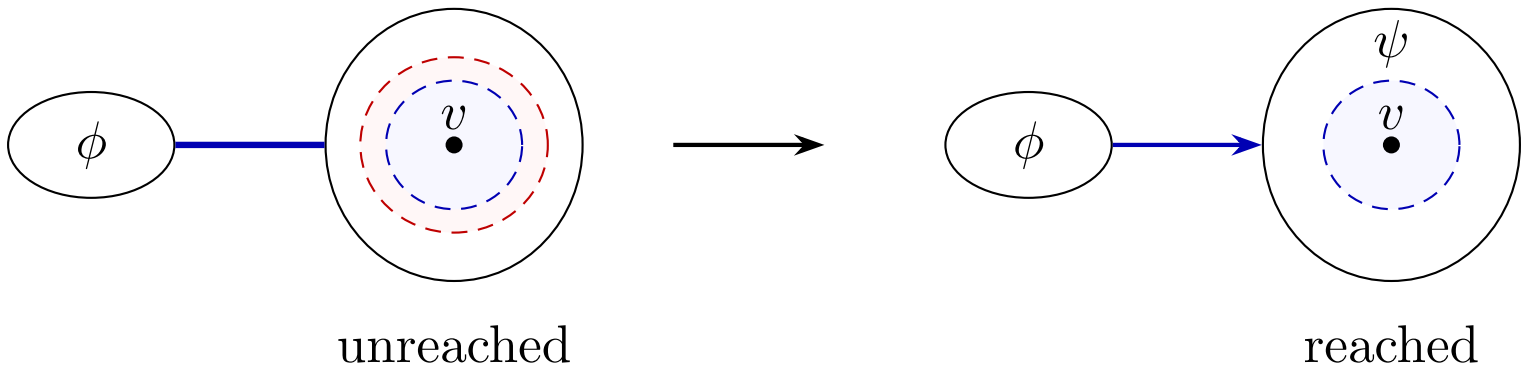
\begin{figure}[htbp]
\centering
\begin{tikzpicture}[>={Stealth[length=2mm,width=1.4mm]},font=\small,
  frag/.style={draw,ellipse,fill=white,minimum width=11mm,minimum height=7mm,inner sep=1pt},
  vertex/.style={circle,fill=black,minimum size=3.2pt,inner sep=0pt}]
  \node[frag] (a) at (0,0) {$\phi$};
  \node[frag,minimum width=17mm,minimum height=18mm] (v) at (2.4,0) {};
  \node[tipboundary,draw=red!75!black,fill=red!3,ellipse,
    minimum width=12.4mm,minimum height=11.6mm,inner sep=1pt] at (v.center) {};
  \node[tipboundary,draw=blue!70!black,fill=blue!3,ellipse,
    minimum width=9mm,minimum height=8.5mm,inner sep=1pt] at (v.center) {};
  \node[vertex,label={[inner sep=1pt]above:$v$}] at (v.center) {};
  \draw[blue!70!black,very thick] (a)--(v);
  \node[below=1.5mm] at (v.south) {unreached};
  \draw[->,thick,black] (3.85,0)--(4.85,0);
  \node[frag] (b) at (6.2,0) {$\phi$};
  \node[frag,minimum width=17mm,minimum height=18mm] (w) at (8.6,0) {};
  \node[tipboundary,draw=blue!70!black,fill=blue!3,ellipse,
    minimum width=9mm,minimum height=8.5mm,inner sep=1pt] at (w.center) {};
  \node[vertex,label={[inner sep=1pt]above:$v$}] at (w.center) {};
  \node[inner sep=0pt] at ([yshift=6.7mm]w.center) {$\psi$};
  \draw[->,blue!70!black,thick] (b)--(w);
  \node[below=1.5mm] at (w.south) {reached};
\end{tikzpicture}
\caption{Growth in color $c$ (shown in blue) leaves $T_\psi^c=\{v\}$ and
$T_\psi^{\bar c}=\varnothing$. The thick line shows the selected connection
and the arrow shows the new forest edge.}
\label{fig:search-growth}
\end{figure}

With growth alone, a child of color $c$ consists of one tip $v$.
Thus $\{v\}$ is a contact set only in color $\bar c$, so growth alternates
colors along every path from a root. An eligible connection between trees
joins two such paths into an alternating path between agreement nodes.

\subsection{Contractions}\label{subsec:contractions}

For a contraction, the search strategy (Section~\ref{subsec:search})
selects a single eligible connection joining
two fragments $\phi,\psi$ of the same tree. Let $\alpha$ be their lowest
common ancestor. The paths from $\alpha$ to $\phi$ and $\psi$ are the
\emph{branches}. One is \emph{empty} if $\alpha=\phi$ or $\alpha=\psi$.

\begin{figure}[htbp]
\centering
\begin{tikzpicture}[>={Stealth[length=2mm,width=1.4mm]},font=\small,
  frag/.style={draw,ellipse,fill=white,minimum width=10mm,minimum height=6mm,inner sep=1pt},
  withtips/.style={frag,minimum width=15mm,minimum height=14mm},
  tipset/.style={tipboundary,draw=red!75!black,text=red!75!black,ellipse,
    fill=red!3,inner xsep=3pt,inner ysep=1.5pt}]
  \filldraw[fill=black!3,draw=gray,dashed,rounded corners=9pt]
    (-2.4,-.55) rectangle (2.4,-5.15);
  \node[frag] (a) at (0,0) {$\alpha$};
  \node[withtips] (b) at (-1.4,-1.5) {};
  \node at (-1.4,-1.18) {$\beta$};
  \node[tipset] at (-1.4,-1.78) {$P$};
  \node[withtips] (g) at (1.4,-1.5) {};
  \node at (1.4,-1.18) {$\gamma$};
  \node[tipset] at (1.4,-1.78) {$Q$};
  \node[frag] (k) at (-1.4,-3) {$\kappa$};
  \node[frag] (l) at (1.4,-3) {$\lambda$};
  \node[frag] (p) at (-1.4,-4.5) {$\phi$};
  \node[frag] (q) at (1.4,-4.5) {$\psi$};
  \draw[->,red!75!black,thick] (a)--(b);
  \draw[->,red!75!black,thick] (a)--(g);
  \draw[->,blue!70!black,thick] (b)--(k);
  \draw[->,blue!70!black,thick] (g)--(l);
  \draw[->,red!75!black,thick] (k)--(p);
  \draw[->,red!75!black,thick] (l)--(q);
  \draw[blue!70!black,very thick] (p)--(q);
  \draw[->,thick,black] (2.9,-2.3)--(3.9,-2.3);
  \node[frag] (aa) at (6,0) {$\alpha$};
  \node[withtips,minimum width=22mm,minimum height=15mm] (e) at (6,-2.3) {};
  \node at (6,-1.98) {$\eta$};
  \node[tipset] at (6,-2.58) {$P\cup Q$};
  \draw[->,red!75!black,thick] (aa)--(e);
\end{tikzpicture}
\caption{Partial contraction with $g(\beta)=g(\gamma)$.
For the common color $c$ (shown in red), put $P\coloneqq T_\beta^c$
and $Q\coloneqq T_\gamma^c$. Then $T_\eta^c=P\cup Q$ and
$T_\eta^{\bar c}=\varnothing$. The tipsets of $\kappa,\lambda,\phi,\psi$ dissolve.}
\label{fig:partial-contraction}
\end{figure}
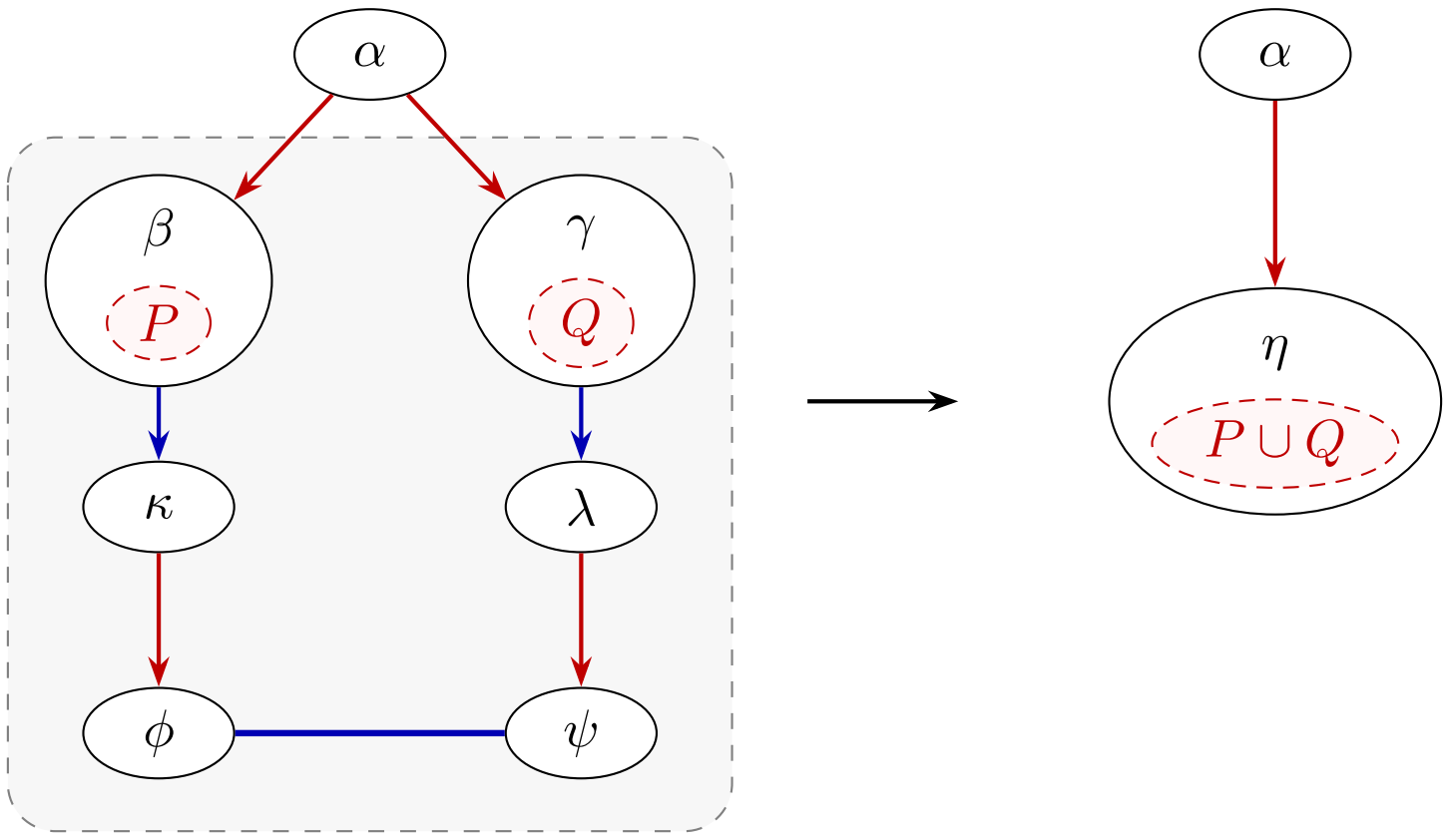

A \emph{contraction} merges the fragments on the path from $\phi$ to $\psi$,
except possibly $\alpha$, into one fragment $\eta$ on the union of their
nodesets. If both branches are nonempty, let $\beta,\gamma$ be the
children of $\alpha$ on them. The colors in
Figures~\ref{fig:partial-contraction}--\ref{fig:empty-branch} are illustrative.
If $\beta,\gamma$ have the same growth level $g$, then both have
the color of tipset operation $g$.

\phantomsection\label{not:partial}\emph{Partial contraction.}
If both branches are nonempty and $g(\beta)=g(\gamma)$, merge
the path except for $\alpha$ into a new child $\eta$ of $\alpha$.
Put $c\coloneqq c(\beta)=c(\gamma)$ and set
\[
 g(\eta)\coloneqq g(\beta)\;(=g(\gamma)),\qquad c(\eta)\coloneqq c,\qquad
 T_\eta^c\coloneqq T_\beta^c\cup T_\gamma^c,\qquad
 T_\eta^{\bar c}\coloneqq\varnothing.
\]
All tipsets on the branches strictly below $\beta$ or $\gamma$
dissolve. Their nodes stay in $V_\eta$ but cease to be tips.

Only a partial contraction can create a tipset with several nodes
(Figure~\ref{fig:partial-contraction}). For tips $p$ of $\beta$ and
$q$ of $\gamma$, the union makes $\{p,q\}^c$ a contact set of $\eta$.
Why require equal growth levels? A contact set of $\alpha$ at the
common level has odd adjacency in $\mathcal I_c$ to both $p$ and $q$,
hence even adjacency to the pair. If the levels differ, a contact set of
$\alpha$ at the smaller level has odd adjacency in its color to just one of
$p,q$ (Lemma~\ref{lem:growth-adjacency}).

\phantomsection\label{not:full}\emph{Full contraction.}
Contract the entire path from $\phi$ to $\psi$, including $\alpha$,
if one branch is empty or if both are nonempty and $g(\beta)\ne g(\gamma)$.
This is the direct analogue of Edmonds' blossom contraction.
Set $g(\eta)\coloneqq g(\alpha)$. If $\alpha$ is a root, so is $\eta$,
with growth level zero and no color. Otherwise $\eta$ inherits $\alpha$'s
parent and $c(\eta)\coloneqq c(\alpha)$. In either case set
\[
  T_\eta^c\coloneqq T_\alpha^c\quad\text{for all }c\in\{0,1\}.
\]
All other tipsets on the path dissolve (Figures~\ref{fig:full-contraction}
and~\ref{fig:empty-branch}).

\begin{figure}[!hb]
\centering
\begin{minipage}[t]{.505\linewidth}
\centering
\begin{tikzpicture}[>={Stealth[length=2mm,width=1.4mm]},font=\small,
  frag/.style={draw,ellipse,fill=white,minimum width=10mm,minimum height=6mm,inner sep=1pt},
  withtips/.style={frag,minimum width=15mm,minimum height=14mm},
  tipset/.style={tipboundary,draw=blue!70!black,text=blue!70!black,ellipse,
    fill=blue!3,inner xsep=3pt,inner ysep=1.5pt}]
  \filldraw[fill=black!3,draw=gray,dashed,rounded corners=9pt]
    (-2.2,1) rectangle (2.2,-5.15);
  \node[withtips] (a) at (0,0) {};
  \node at (0,.32) {$\alpha$};
  \node[tipset] at (0,-.28) {$H$};
  \node[frag] (b) at (-1.4,-1.5) {$\beta$};
  \node[frag] (g) at (1.4,-1.5) {$\gamma$};
  \node[frag] (k) at (-1.4,-3) {$\kappa$};
  \node[frag] (l) at (1.4,-3) {$\lambda$};
  \node[frag] (p) at (-1.4,-4.5) {$\phi$};
  \node[frag] (q) at (1.4,-4.5) {$\psi$};
  \draw[->,blue!70!black,thick] (0,1.6)--(a);
  \draw[->,red!75!black,thick] (a)--(b);
  \draw[->,blue!70!black,thick] (a)--(g);
  \draw[->,blue!70!black,thick] (b)--(k);
  \draw[->,red!75!black,thick] (g)--(l);
  \draw[->,red!75!black,thick] (k)--(p);
  \draw[->,blue!70!black,thick] (l)--(q);
  \draw[blue!70!black,very thick] (p)--(q);
  \draw[->,thick,black] (2.55,-2.3)--(3.25,-2.3);
  \node[withtips,minimum width=23mm,minimum height=19mm] (e) at (4.8,-2.3) {};
  \node[font=\normalsize] at ([yshift=4mm]e.center) {$\eta$};
  \node[tipset] at ([yshift=-3.3mm]e.center) {$H$};
  \draw[->,blue!70!black,thick] ([yshift=10mm]e.north)--(e.north);
\end{tikzpicture}
\caption{Full contraction with $g(\beta)\ne g(\gamma)$.
The fragment $\eta$ inherits $\alpha$'s parent edge and tipset~$H$.}
\label{fig:full-contraction}
\end{minipage}\hfill
\begin{minipage}[t]{.46\linewidth}
\centering
\begin{tikzpicture}[>={Stealth[length=2mm,width=1.4mm]},font=\small,
  frag/.style={draw,ellipse,fill=white,minimum width=10mm,minimum height=6mm,inner sep=1pt},
  withtips/.style={frag,minimum width=15mm,minimum height=14mm},
  tipset/.style={tipboundary,draw=blue!70!black,text=blue!70!black,ellipse,
    fill=blue!3,inner xsep=3pt,inner ysep=1.5pt}]
  \filldraw[fill=black!3,draw=gray,dashed,rounded corners=9pt]
    (-1.2,1) rectangle (2,-5.15);
  \node[withtips] (a) at (0,0) {};
  \node at (0,.32) {$\alpha$};
  \node[tipset] at (0,-.28) {$H$};
  \node[frag] (b) at (0,-1.5) {$\beta$};
  \node[frag] (k) at (0,-3) {$\kappa$};
  \node[frag] (q) at (0,-4.5) {$\psi$};
  \draw[->,blue!70!black,thick] (0,1.6)--(a);
  \draw[->,red!75!black,thick] (a)--(b);
  \draw[->,blue!70!black,thick] (b)--(k);
  \draw[->,red!75!black,thick] (k)--(q);
  \draw[blue!70!black,very thick] (a.east)
    .. controls (1.8,-.9) and (1.8,-3.6) .. (q.east);
  \draw[->,thick,black] (2.35,-2.3)--(3.05,-2.3);
  \node[withtips,minimum width=23mm,minimum height=19mm] (e) at (4.55,-2.3) {};
  \node[font=\normalsize] at ([yshift=4mm]e.center) {$\eta$};
  \node[tipset] at ([yshift=-3.3mm]e.center) {$H$};
  \draw[->,blue!70!black,thick] ([yshift=10mm]e.north)--(e.north);
\end{tikzpicture}
\caption{Full contraction with an empty branch ($\alpha=\phi$).
The curve shows the selected connection.}
\label{fig:empty-branch}
\end{minipage}
\end{figure}

Any child outside the contraction whose parent is merged becomes a
child of $\eta$, keeping its growth level and color.

Within the contraction, number the dissolutions in decreasing order
of the growth levels of the fragments losing their tips. These growth
levels are distinct by Lemma~\ref{lem:dissolution-ranks}.
In a partial contraction number the union last. Recompute eligibility
only after the whole contraction.

\begin{lemma}\label{lem:forest-connections}
For every child $\phi$ in the current search forest, some contact set
of its current parent has contact level $g(\phi)$ in color $c(\phi)$ and a
forest connection to a tip of $\phi$.
\end{lemma}
\begin{proof}
At growth the chosen contact set has this property. When its fragment
is enlarged, it stays a contact set since the tipset in its color can
only dissolve, stay unchanged or gain tips outside the set.
In a full contraction the new fragment inherits the assertion from
$\alpha$ if $\alpha$ has a parent. In a partial contraction the contact
set for either of the two first children still has odd adjacency to
one of the tips in their union.
\end{proof}

\subsection{Search strategy}\label{subsec:search}

At each step select one eligible connection, giving precedence to growth.
In each rule, minimize jointly over the color $c\in\{0,1\}$ and the
eligible connections of that color. Break ties arbitrarily.

\begin{enumerate}
\setlength{\itemsep}{2pt}\setlength{\parsep}{0pt}
\item If growth is possible, minimize $\ell(S^c)$ over connections from
a contact set $S^c$ of a reached fragment to an unreached singleton.
\item Otherwise minimize $\ell(S^c)+\ell(H^c)$ over connections joining
contact sets $S^c,H^c$ of reached fragments. Contract if the fragments belong to the
same tree. If they belong to different trees, report a breakthrough.
\end{enumerate}
If neither choice is possible, the search is exhausted.

We keep a \emph{record} for each tipset operation, indexed by its
contact level. At initialization store the root and color $(r,c)$.
For growth from a contact set of level $i$ to $\{v\}$ store $(v,i)$.

For a contraction store a triple $(i,j,b)$ for each tipset operation.
Use the same two contact levels $i,j$ of the selected connection
throughout the contraction. Their order is immaterial. For the dissolution of the
tipset of a fragment $\xi$ put $b\coloneqq g(\xi)$. For a union put
$b\coloneqq g(\beta)=g(\gamma)$.

\begingroup
\setlength{\intextsep}{7pt}
\begin{figure}[!htbp]
\setlength{\abovecaptionskip}{5pt}
\centering
\begin{minipage}{0.97\linewidth}
\small
\hrule
\smallskip
\textbf{Procedure} $\textsc{Search}(\mathcal{I}_0,\mathcal{I}_1,A)$
\begin{tabbing}
\hspace{1.2em}\=\hspace{1.2em}\=\hspace{1.2em}\=\kill
Initialize the forest and record both dissolutions for each root.\\
\textbf{while} an eligible connection exists \textbf{do}\\
\> \textbf{if} some eligible connection leads to an unreached singleton \textbf{then}\\
\>\> Over both colors, minimize the contact level at the reached end. Perform one growth step.\\
\> \textbf{else}\\
\>\> Over both colors, choose a connection of color $c$ minimizing the sum of its contact levels $k_1,k_2$.\\
\>\> \textbf{if} it joins the trees of $s_1,s_2\in A$ \textbf{then return} $(s_1,k_1),(s_2,k_2),c$ and the search records.\\
\>\> \textbf{if} both branches start with children of equal growth level \textbf{then} contract partially.\\
\>\> \textbf{else} contract fully.\\
\> Record the tipset operations in the prescribed order.\\
\textbf{return} \textsc{Exhausted}.
\end{tabbing}
\hrule
\end{minipage}
\caption{One search.}
\label{fig:search-pseudocode}
\end{figure}
\endgroup

A fragment can have exponentially many contact sets. Which ones must the search test?

\begin{lemma}\label{lem:small-ranks}
Let $S^c$ be a nonempty colored set with $\ell(S^c)=i<\infty$.
Then $S$ can be partitioned into contact sets $S_1,\ldots,S_k$ in color
$c$ with $|S_j|\le 2$ and $\ell(S_j^c)\le i$ for every $j$.
\end{lemma}
\begin{proof}
Just after tipset operation $i$, $|S\cap P|$ is even for each tipset $P$ of
color $c$. Partition each $S\cap P$ into pairs and take the remaining
nodes of $S$ as singletons. Each part $S_j$ satisfies the same parity
conditions, so $\ell(S_j^c)\le i$. Since tipsets never split, $S_j$
lies in one current fragment. Its finite level makes it a contact set.
\end{proof}

\begin{lemma}\label{lem:eligible-connection-cases}
Suppose an eligible connection joins contact sets $A,B$ in color $c$.
Then an eligible connection of the same color joins contact sets
$A_1\subseteq A$ and $B_1\subseteq B$ with
\[
  |A_1|,|B_1|\le 2,\qquad
  \ell(A_1^c)\le\ell(A^c),\qquad \ell(B_1^c)\le\ell(B^c).
\]
\end{lemma}
\begin{proof}
In each reached fragment the contact set has finite level, so partition
it as in Lemma~\ref{lem:small-ranks}. In an unreached fragment the
contact set is already a singleton. Since $A$ and $B$ have odd adjacency
in $\mathcal I_c$, some part $A_1$ of $A$ has odd adjacency to some
part $B_1$ of $B$.
\end{proof}

Thus the search need only test the three combinations of singletons and pairs in Figure~\ref{fig:eligible-connections}.

\begingroup
\setlength{\intextsep}{7pt}
\begin{figure}[!htb]
\setlength{\abovecaptionskip}{5pt}
\centering
\begin{tikzpicture}[font=\small,
  vertex/.style={circle,fill=black,minimum size=3.2pt,inner sep=0pt},
  tips/.style={tipboundary,draw=red!75!black,fill=red!3,ellipse,
    minimum width=16mm,minimum height=22mm},
  contact/.style={draw=orange!70!black,fill=orange!10,line width=.65pt,
    rounded corners=2.5mm,minimum width=8.6mm,minimum height=8.6mm,inner sep=0pt},
  pair/.style={contact,minimum height=16mm},
  setname/.style={text=orange!55!black,inner sep=0pt},
  edge/.style={red!75!black,thick}]
  \node[contact] at (0,.14) {};
  \node[contact] at (1.6,.14) {};
  \node[vertex,label={above:$u$}] (u) at (0,0) {};
  \node[vertex,label={above:$v$}] (v) at (1.6,0) {};
  \draw[edge] (u)--(v);
  \node[setname] at (0,1.52) {$A$};
  \node[setname] at (1.6,1.52) {$B$};
  \node at (.8,-1.68) {(a) Two singletons};

  \node[tips] at (4.2,0) {};
  \node[pair] at (4.2,0) {};
  \node[contact] at (6,.14) {};
  \node[setname] at (4.2,1.52) {$A$};
  \node[setname] at (6,1.52) {$B$};
  \node[vertex,label={left:$p$}] (p) at (4.34,.5) {};
  \node[vertex,label={left:$q$}] (q) at (4.34,-.5) {};
  \node[vertex,label={above:$u$}] (w) at (6,0) {};
  \draw[edge] (p)--(w);
  \node at (5.1,-1.68) {(b) Pair and singleton};

  \node[tips,minimum width=25mm,minimum height=25mm] at (9.1,0) {};
  \node[tips] at (12,0) {};
  \node[pair] at (9.45,0) {};
  \node[pair] at (12,0) {};
  \node[setname] at (9.45,1.52) {$A$};
  \node[setname] at (12,1.52) {$B$};
  \node[vertex,label={left:$p$}] (pp) at (9.59,.5) {};
  \node[vertex,label={left:$q$}] (qq) at (9.59,-.5) {};
  \node[vertex,label={left:$r$}] (r) at (8.60,0) {};
  \node[vertex,label={right:$s$}] (s) at (11.86,.5) {};
  \node[vertex,label={right:$t$}] (t) at (11.86,-.5) {};
  \draw[edge] (pp)--(s);
  \draw[edge] (pp)--(t);
  \draw[edge] (qq)--(t);
  \node at (10.55,-1.68) {(c) Two pairs};
\end{tikzpicture}
\caption{Eligible connections in color $c$, shown in red.
Solid outlines enclose contact sets and dashed ovals enclose tipsets of color $c$.
In (c), $r$ is a tip outside $A$.}
\label{fig:eligible-connections}
\end{figure}
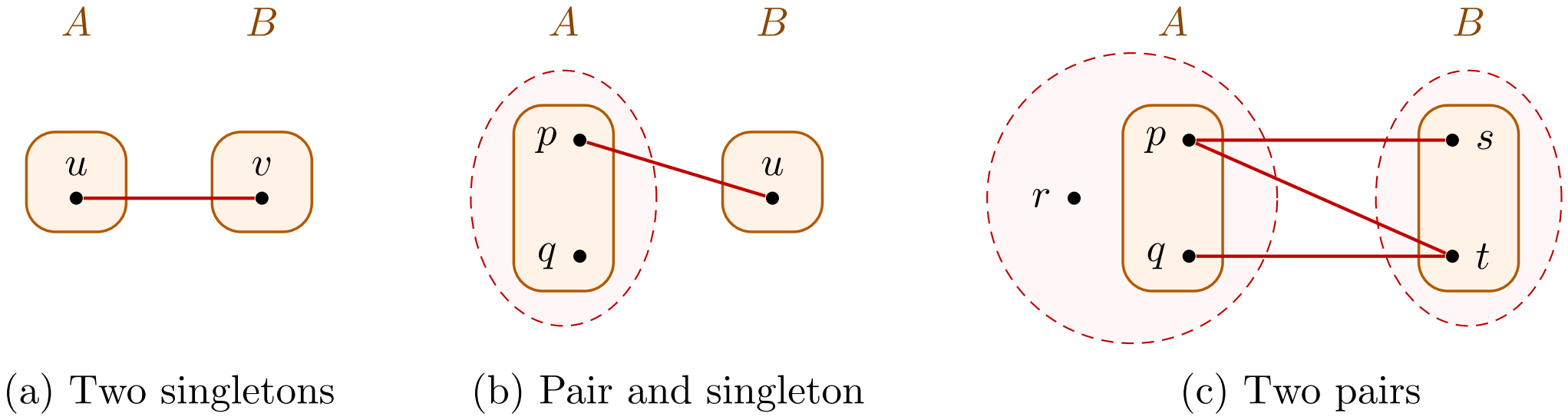
\endgroup

\filbreak
\section{Contact levels and probes}\label{sec:search-properties}

Lemma~\ref{lem:eligible-connection-cases} reduces the search to singletons
and pairs. Can we fix just one such set at each positive finite level
and still make the same choices of fragments and levels? As we shall
see in Section~\ref{subsec:contact-spaces}, each tipset operation removes
one independent parity condition. We shall use the indicator of the
chosen set to extend a basis of the solution space.

\subsection{Contact and tip spaces}\label{subsec:contact-spaces}
\begingroup
\setlength{\abovedisplayskip}{7pt}\setlength{\belowdisplayskip}{7pt}
\setlength{\abovedisplayshortskip}{3pt}\setlength{\belowdisplayshortskip}{4pt}

We work in the vector space $\mathcal V\coloneqq\mathbb F_2^V\oplus\mathbb F_2^V$.
The first $|V|$ coordinates correspond to color $0$ and the next $|V|$ to color $1$.
For $x\in\mathcal V$, write $x^c\in\mathbb F_2^V$ for its component in color $c$.
For $X\subseteq V$, let \phantomsection\label{not:color-indicator}$\mathds{1}(X^c)$
have $\mathds{1}(X)$ in component $c$ and zero in the other.

\begin{definition}[Contact and tip spaces]\label{def:contact-spaces}
Suppose the search has performed $m$ tipset operations and let $0\le i\le m$.
The \emph{contact space} $\mathcal C_i$
is spanned by the indicators $\mathds{1}(S^c)$ of all contact sets $S^c$
with $\ell(S^c)\le i$. The \emph{tip space} $\mathcal T_i$ is spanned by the
indicators $\mathds{1}(P^c)$ of all nonempty tipsets $P^c$
present after $i$ tipset operations. In both spans, $c$ ranges over $\{0,1\}$.
\end{definition}

\begin{lemma}\label{lem:tipset-basis}
For all $0\le i\le m$, we have $\mathcal T_i=\mathcal C_i^\perp$.
The indicators $\mathds{1}(P^c)$ of the nonempty tipsets $P^c$ after
$i$ tipset operations form a basis of $\mathcal T_i$.
\end{lemma}
\begin{proof}
The tipset indicators have disjoint nonempty supports, so they are
linearly independent. A vector $x$ belongs to $\mathcal T_i^\perp$
exactly when $x\cdot\mathds{1}(P^c)=\sum_{v\in P}x^c(v)=0$ for every such $P^c$.

By Definition~\ref{not:rank}, every generator of $\mathcal C_i$ satisfies
these equations. Conversely, in any solution $x$, the support of $x^c$
has level at most $i$ in color $c$. By Lemma~\ref{lem:small-ranks}, each
nonempty support splits into contact sets of level at most $i$, so
$x\in\mathcal C_i$. Thus $\mathcal T_i^\perp=\mathcal C_i$.
\end{proof}

\begin{definition}\label{def:flag}
A \emph{flag} is a finite chain of subspaces
$\mathcal U_0\subsetneq\cdots\subsetneq\mathcal U_r$~\cite[pp.~12--13]{KM1997}.
Put $d_i\coloneqq\dim\mathcal U_i$. A \emph{flag-adapted basis} is an
ordered basis $(x_1,\ldots,x_{d_r})$ of $\mathcal U_r$ such that
$\mathcal U_i=\langle x_1,\ldots,x_{d_i}\rangle$ for all $0\le i\le r$.
\end{definition}

Initially all tipsets are singletons. A dissolution removes one basis
vector of the tip space, and a union replaces two by their sum.
Hence Lemma~\ref{lem:tipset-basis} gives two flags
\[
\begin{aligned}
  \{0\}=\mathcal C_0 &\subsetneq \mathcal C_1\subsetneq\cdots\subsetneq \mathcal C_m,
  &\qquad \dim\mathcal C_i&=i,\\
  \mathcal V=\mathcal T_0 &\supsetneq \mathcal T_1\supsetneq\cdots\supsetneq \mathcal T_m,
  &\qquad \dim\mathcal T_i&=2|V|-i.
\end{aligned}
\]

\begin{corollary}\label{cor:space-membership}
For every $Z\subseteq V$, color $c$ and $0\le i\le m$,
\[
\begin{aligned}
  \mathds{1}(Z^c)\in\mathcal C_i &\iff \ell(Z^c)\le i,\\
  \mathds{1}(Z^c)\in\mathcal T_i &\iff
    \text{$Z$ is the disjoint union of some tipsets of color $c$ after $i$ tipset operations.}
\end{aligned}
\]
\end{corollary}

\phantomsection\label{not:vector-level}%
The \emph{level} $\ell(x)$ of a vector $x\in\mathcal V$ is the least
$i$ with $x\in\mathcal C_i$, or $\infty$ if there is none.
By Corollary~\ref{cor:space-membership}, $\ell(\mathds{1}(S^c))=\ell(S^c)$.

\begin{corollary}\label{cor:flag-pairing}
Let $1\le i\le m$ and $z\in\mathcal T_{i-1}\setminus\mathcal T_i$. Then
\[
  \mathcal T_{i-1}=\mathcal T_i\oplus\langle z\rangle,\qquad
  \mathcal C_{i-1}=\mathcal C_i\cap\langle z\rangle^\perp.
\]
\end{corollary}
\begin{proof}
The first equality follows from $\dim\mathcal T_{i-1}=\dim\mathcal T_i+1$.
Taking orthogonal complements gives the second by Lemma~\ref{lem:tipset-basis}.
\end{proof}

\begin{corollary}\label{cor:rank-test}
Suppose tipset operation $i$ has color $c$ and let $S\subseteq V$ satisfy $\ell(S^c)\le i$.
\begin{enumerate}
\setlength{\itemsep}{2pt}\setlength{\parsep}{0pt}\setlength{\topsep}{3pt}
\item If tipset operation $i$ dissolves $P$, then $\ell(S^c)=i$ exactly when $|S\cap P|$ is odd.
\item If tipset operation $i$ unites $P$ and $Q$, then $\ell(S^c)=i$ exactly when
$|S\cap P|$ and $|S\cap Q|$ are odd.
\end{enumerate}
\end{corollary}
\begin{proof}
In both cases $\mathds{1}(P^c)\in\mathcal T_{i-1}\setminus\mathcal T_i$
and $\mathds{1}(S^c)\in\mathcal C_i$ by Corollary~\ref{cor:space-membership}.
Thus $|S\cap P|$ is odd exactly when $\ell(S^c)=i$ by Corollary~\ref{cor:flag-pairing}.
At a union the same argument applies to $Q$.
\end{proof}

We now construct a flag-adapted basis of $\mathcal C_m$ from indicators
of contact sets of size at most two.

\begin{definition}[Probes]\label{def:representative}
At tipset operation $j$ in color $c$, choose a colored set $P_j$,
called the \emph{probe} of level $j$. If a tipset $H$ dissolves,
choose a \emph{1-probe} $P_j\coloneqq\{p\}^c$ with $p\in H$.
If two tipsets $H,K$ unite, choose a \emph{2-probe}
$P_j\coloneqq\{p,q\}^c$ with $p\in H$ and $q\in K$.
These choices are completely arbitrary and remain fixed.
Write $\pi_j\coloneqq\mathds{1}(P_j)$ for the indicator of the probe.
\end{definition}

For example, if tipset operation $j$ unites red tipsets $\{p,q\}$ and $\{t\}$,
$P_j$ can be $\{p,t\}^0$ or $\{q,t\}^0$.

\begin{corollary}\label{cor:contact-basis}
For all $1\le j\le m$, $P_j$ is a contact set and
\[
  \ell(P_j)=j,\qquad
  \mathcal C_j=\langle\pi_1,\ldots,\pi_j\rangle.
\]
\end{corollary}
\begin{proof}
By construction $P_j$ is a contact set of level at most $j$.
Corollary~\ref{cor:rank-test} gives equality, so $\pi_j\in\mathcal C_j\setminus\mathcal C_{j-1}$
by Corollary~\ref{cor:space-membership}. The span formula follows since $\dim\mathcal C_j=j$.
\end{proof}

\begin{lemma}\label{lem:rank-invariant}
Let $S^c$ be a nonempty colored set with $\ell(S^c)=i<\infty$.
For each current fragment $\phi$, put $S_\phi\coloneqq S\cap V_\phi$.
Each nonempty $S_\phi$ is a contact set of $\phi$ in color $c$.
Let $\psi$ be the fragment containing the probe $P_i$. Then
\[
  \ell(S_\psi^c)=i,\qquad
  \ell(S_\phi^c)<i\quad\text{for all }\phi\ne\psi.
\]
In particular, all contact sets of level $i$ lie in $\psi$ and have color $c$.
\end{lemma}
\begin{proof}
Expand any vector $x\in\mathcal V$ of level $i$ in the probe basis
of Corollary~\ref{cor:contact-basis} and group the terms by fragment
and color. Each nonempty sum has level equal to its largest index.
It is therefore the indicator of a contact set in its fragment, and
only the sum containing $\pi_i$ has level $i$.
For $x=\mathds{1}(S^c)$ these sums are precisely the indicators
$\mathds{1}(S_\phi^c)$ with $S_\phi\ne\varnothing$.
\end{proof}

\par\endgroup

\subsection{Adjacency between fragments}\label{subsec:fragment-adjacency}
\begingroup
\linespread{0.96}\selectfont
\setlength{\abovedisplayskip}{5pt minus 2pt}\setlength{\belowdisplayskip}{5pt minus 2pt}
\setlength{\abovedisplayshortskip}{3pt}\setlength{\belowdisplayshortskip}{4pt}

Fix a contact set $S^c$ of a current fragment $\phi$.
What is the least level $r$ of a contact set $H^c$ to which $S^c$ has an
eligible connection? At that level, does the choice of $H^c$ matter?
To answer these questions, put $Z\coloneqq N_{\mathcal I_c}^{\mathrm{odd}}(S)-V_\phi$ and
$z\coloneqq\mathds{1}(Z^c)$.
Lemma~\ref{lem:outside-tipsets} shows how to compute $r$ from $z$.
Corollary~\ref{cor:minimum-rank} shows that if $r$ is finite, any contact
set of level $r$ will do.

\begin{lemma}\label{lem:outside-tipsets}
Let $r$ be the least level of a contact set joined to $S^c$ by an eligible connection. Then
\[
  r=\min\{i:z\not\perp\mathcal C_i\}
   =\min\{i:z\notin\mathcal T_i\},
\]
where $\min\varnothing\coloneqq\infty$.
\end{lemma}
\begin{proof}
For a contact set $H^c$ with $\ell(H^c)<\infty$, an eligible connection
joins $S^c$ to $H^c$ precisely when $\mathds{1}(H^c)\cdot z=1$. The first equality follows
from Definition~\ref{def:contact-spaces} and the second from
Lemma~\ref{lem:tipset-basis}.
\end{proof}

\begin{corollary}\label{cor:minimum-rank}
Let $S^c$ be a contact set and let $r<\infty$ be the least level of a
contact set joined to $S^c$ by an eligible connection. Then $S^c$ has
an eligible connection to every contact set of level $r$.
\end{corollary}
\begin{proof}
Since one such set is joined to $S^c$, all have color $c$ by
Lemma~\ref{lem:rank-invariant}. For any such $H^c$,
$\mathds{1}(H^c)\in\mathcal C_r\setminus\mathcal C_{r-1}$ by
Corollary~\ref{cor:space-membership}, while $z\in\mathcal T_{r-1}\setminus\mathcal T_r$
by Lemma~\ref{lem:outside-tipsets}. Hence $\mathds{1}(H^c)\cdot z=1$
by Corollary~\ref{cor:flag-pairing}, so the connection is eligible.
\end{proof}

Thus $r$ is the first index $j$ for which $\pi_j\cdot z=1$, or $\infty$ if none exists.

For an unreached singleton $\{v\}$, apply Lemma~\ref{lem:outside-tipsets}
with $S^c=\{v\}^c$. Then $Z$ is just $N_{\mathcal I_c}(v)$, and the least contact
level allowing growth to $\{v\}$ in color $c$ is the first $i$ such that
$z\notin\mathcal T_i$.

\begin{lemma}\label{lem:growth-order}
Successive growth steps assign nondecreasing growth levels. Once the forest starts
growing from a fragment $\phi$, it continues to grow from $\phi$ until
every neighbor of $\phi$ in the search graph has been reached.
These consecutive steps may use either color.
\end{lemma}
\begin{proof}
Growth uses the least level of a probe joined to an unreached singleton
(Corollaries~\ref{cor:contact-basis} and~\ref{cor:minimum-rank}).
Existing probes can only lose unreached neighbors, and new probes have
higher levels. Hence growth levels never decrease.

Growth from $\phi$ uses only levels introduced when $\phi$ was created.
For a singleton this is immediate. If a contraction created $\phi$, no
older probe had an unreached neighbor at the time, since growth had priority.
The levels introduced together are consecutive and belong only to $\phi$
by Lemma~\ref{lem:rank-invariant}, so no other fragment can intervene.
\end{proof}

\begin{samepage}
\begin{lemma}\label{lem:growth-rank-order}
Growth levels in the current search forest have the following properties.
\setlength{\topsep}{3pt}
\begin{enumerate}
\setlength{\itemsep}{1pt}\setlength{\parsep}{0pt}
\item Distinct non-root fragments $\beta,\gamma$ with $g(\beta)=g(\gamma)$
have the same parent.
\item Growth levels increase strictly along every path from a root.
\end{enumerate}
\end{lemma}
\end{samepage}
\begin{proof}
By Lemmas~\ref{lem:forest-connections} and~\ref{lem:rank-invariant},
the parent of every child of growth level $i$ contains $P_i$, proving (1).

A child of a root has positive growth level. For a new child $\psi$
of a non-root fragment $\phi$, Lemma~\ref{lem:growth-order} gives
$g(\psi)\ge g(\phi)$, with equality excluded by (1). Contraction only
deletes terms from the sequence of growth levels along a path.
\end{proof}

\begin{lemma}\label{lem:dissolution-ranks}
Fragments whose tipsets dissolve in the same contraction have distinct growth levels.
\end{lemma}
\begin{proof}
By Lemma~\ref{lem:growth-rank-order}(1), a tie requires a common parent.
Only the first children $\beta,\gamma$ on the two branches can tie.
If $g(\beta)=g(\gamma)$, their tipsets unite and neither dissolves.
\end{proof}

As the next lemma shows, any contact set of the parent at level
$g(\phi)$ determines the tips of $\phi$.

\begin{lemma}\label{lem:growth-adjacency}
Let $\phi$ be a non-root fragment of the current search forest.
Put $g\coloneqq g(\phi)$ and $c\coloneqq c(\phi)$.
For either color $d$ and every $S\subseteq V$ with $\ell(S^d)\le g$,
\[
  N_{\mathcal I_d}^{\mathrm{odd}}(S)\cap V_\phi
  =\begin{cases}
    \varnothing & \text{if $\ell(S^d)<g$ or $c\ne d$,}\\
    T_\phi^c & \text{if $\ell(S^d)=g$ and $c=d$.}
  \end{cases}
\]
\end{lemma}
\begin{proof}
Just before growth creates $\phi$ on $\{v\}$, split $S^d$ by fragment
(Lemma~\ref{lem:rank-invariant}). Each part below level $g$ has even
adjacency to $v$ by minimality over both colors.
If $\ell(S^d)=g$, the unique part of level $g$ has color $c$ and
odd adjacency to $v$ by Corollary~\ref{cor:minimum-rank}.

A contraction keeps the tips at the minimum growth level
(Section~\ref{subsec:contractions} and Lemma~\ref{lem:growth-rank-order}).
By induction the other fragments contribute nothing to the odd neighborhood.
\end{proof}

\begin{lemma}\label{lem:selected-ranks}
Suppose the search selects an eligible connection with contact levels
$i,j$. Let $S^c,H^c$ be contact sets of distinct fragments at the time
of selection, with
\begin{equation}\label{eq:selected-ranks}
  \ell(S^c)\le i,\qquad \ell(H^c)\le j.
\end{equation}
At growth to $\{v\}$, take $j=\infty$ and require $H=\{v\}$.
An eligible connection joins $S^c$ and $H^c$ if and only if both
inequalities in~\eqref{eq:selected-ranks} hold with equality.
In that case the connection has the same
color and joins the same two fragments as the selected connection.
\end{lemma}
\begin{proof}
If either inequality is strict, an eligible connection would improve
the choice in Section~\ref{subsec:search}. Conversely, fix the second end
of the selected connection. Then $i$ is minimum at the first end, so
we may replace it by any contact set of level $i$ without changing the
fragment or color (Corollary~\ref{cor:minimum-rank} and Lemma~\ref{lem:rank-invariant}).
At growth this suffices. Otherwise the sum is still minimum, so the same
argument applies to the second end.
\end{proof}

\enlargethispage{1.1\baselineskip}
The next corollary shows that probes preserve the search's choices of
fragments and levels.

\begin{corollary}\label{cor:representatives}
After $m$ tipset operations the search need only consider eligible connections
among the probes $P_1,\ldots,P_m$ and the unreached singletons in both colors.
\end{corollary}
\begin{proof}
By Corollary~\ref{cor:contact-basis} and Lemmas~\ref{lem:rank-invariant}
and~\ref{lem:selected-ranks}, we may replace any contact set $S^c$ in
the selected connection by $P_j$ whenever $\ell(S^c)=j<\infty$.
\end{proof}

\endgroup

\filbreak
\section{Breakthrough: augmentation}\label{sec:augmentation}

The connection selected at breakthrough joins two trees of the search
forest. We show how to remove the agreement at the root of each tree.

\begin{theorem}\label{thm:breakthrough}
Let $s_i\in A$, $i=1,2$, be the agreement nodes in the root fragments
of the two trees joined at breakthrough.
From the output of \textnormal{\textsc{Search}} we can recover sets
$X_0,X_1\subseteq V$ such that $X_0\triangle X_1=\{s_1,s_2\}$ and
$T_0*X_0,T_1*X_1$ are Euler tours with agreement set $A-\{s_1,s_2\}$.
\end{theorem}

We first treat the two trees separately. Removing just the agreement at
$s_i$ requires an odd number of switches. Each switch changes the number
of circuits by one (Lemma~\ref{lem:single-switch}), so the two colors
together must have an odd number of circuits, hence at least three.
For each tree we attain this bound with an Euler tour in one color and
two circuits in the other. We then show that combining the switches
from both trees gives an Euler tour in each color.

\subsection{Reconstructing the switches}\label{subsec:partial-augmentations}

For each tipset operation $k$ we construct a pair of switching sets
$Y_k=(Y_k^0,Y_k^1)$. We call $Y_k$ a \emph{partial augmentation} of
level $k$ because it removes just one agreement
(Lemma~\ref{lem:inheritance}). We take unions and symmetric differences
of pairs of sets componentwise.

Use the records of Section~\ref{subsec:search} in increasing order of
$k$. The record for tipset operation $k$ gives the following rule.
\begin{itemize}
\item \emph{Initialization.} At the dissolution in color $c$ at a root
$s$, put $Y_k^c\coloneqq\{s\}$ and $Y_k^{\bar c}\coloneqq\varnothing$.
\item \emph{Growth.} If the forest grew from a contact set of level $i$
to the singleton $\{v\}$, switch at $v$ in both colors. Put
\[
  Y_k\coloneqq Y_i\cup(\{v\},\{v\}).
\]
\item \emph{Contraction.} Let $i,j$ be the contact levels of the
connection that triggered the contraction. For a dissolution let $b$
be the growth level of the fragment losing its tips. For a union let
$b$ be the common growth level of the two children whose tipsets unite.
Put
\[
  Y_k\coloneqq Y_i\triangle Y_j\triangle Y_b .
\]
\end{itemize}
All levels on the right precede $k$. To see why $Y_b$ occurs in the
last formula, consider a dissolution and name the ends so that the
branch to the contact set of level $j$ contains the fragment losing
its tips. We shall see that $Y_j$ inherits $Y_b$ from the parent of
this fragment. Taking $Y_j\triangle Y_b$ leaves just the switches from
the fragment down to that end. At a union both sides inherit $Y_b$,
so the formula keeps one copy of their common switches.

At breakthrough let $k_1,k_2$ be the contact levels of the selected
connection in the trees of $s_1,s_2$, respectively. Return
\begin{equation}\label{eq:join-switches}
   (X_0,X_1)\coloneqq Y_{k_1}\cup Y_{k_2}.
\end{equation}

\begin{figure}[!htb]
\centering
\setlength{\abovecaptionskip}{5pt}
\begin{tikzpicture}[>={Stealth[length=2mm,width=1.4mm]},font=\small,
  vertex/.style={circle,fill=black,minimum size=3.2pt,inner sep=0pt},
  band/.style={rounded corners=7pt,fill=switchfill!23},
  switchset/.style={inner sep=0pt,font=\normalsize,text=switchfill},
  frag/.style={draw,ellipse,fill=white,minimum width=7.6mm,minimum height=9.6mm,inner sep=0pt},
  contact/.style={draw=orange!70!black,fill=orange!10,line width=.65pt,
    rounded corners=2.5mm,minimum width=7.2mm,minimum height=7.2mm,inner sep=0pt},
  region/.style={rounded corners=9pt},
  growth/.style={->,thick}, selectededge/.style={very thick},
  lab/.style={inner sep=0pt}]
  \definecolor{switchfill}{HTML}{006D61}
  \colorlet{growthred}{red!75!black}
  \colorlet{growthblue}{blue!70!black}
  \def\expandedrow{-3.20cm}
  \foreach \sign/\col in {-1/growthred,1/growthblue}{
    \draw[fill=white] (\sign*2.45,0) ellipse (2.14 and 1.23);
    \draw[tipboundary,draw=\col,fill=\col!3] (\sign*3.59,0) ellipse (.40 and .93);}
  \node[contact] at (-1.31,.51) {};
  \node[contact] at (2.07,.51) {};
  \foreach \i/\x in {1/3.59,2/2.83,3/2.07,4/1.31}{
    \node[vertex] (pa\i) at (-\x,.38) {};
    \node[lab] at (-\x,.65) {$p_{\i}$};
    \node[vertex] at (-\x,-.38) {};
    \node[lab] at (-\x,-.65) {$q_{\i}$};
    \node[vertex] at (\x,-.38) {};
    \node[lab] at (\x,-.65) {$x_{\i}$};
    \ifnum\i<4
      \node[vertex] (ya\i) at (\x,.38) {};
      \node[lab] at (\x,.65) {$y_{\i}$};
    \else
      \node[vertex] at (\x,-.04) {};
      \node[lab,right=5pt] at (\x,-.04) {$y_4$};
    \fi}
  \draw[selectededge,growthblue] (pa4)--(ya3);
  \node[lab] at (0,-1.54) {(a) At breakthrough};
  \begin{scope}[yshift=\expandedrow]
    \foreach \sign in {-1,1}
      \fill[region,black!3] (\sign*.32,1.36) rectangle (\sign*4.54,-1.36);
    \path[band] (-6.94,.53) -- (-5.06,.53) -- (-3.81,-.37)
      -- (-1.25,-.37) -- (-1.25,1.22) -- (-.47,1.22)
      -- (-.47,-1.22) -- (-4.17,-1.22)
      -- (-5.57,-.25) -- (-6.94,-.25) -- cycle;
    \path[band] (6.94,.53) -- (5.06,.53) -- (3.81,-.37)
      -- (1.64,-.37) -- (2.31,.45) -- (2.31,1.22)
      -- (1.57,1.22) -- (.47,.18) -- (.47,-1.22) -- (4.17,-1.22)
      -- (5.57,-.25) -- (6.94,-.25) -- cycle;
    \foreach \sign in {-1,1}
      \draw[region,gray,dashed] (\sign*.32,1.36) rectangle (\sign*4.54,-1.36);
    \foreach \i/\x in {1/4.04,2/2.98,3/1.92,4/.86}{
      \node[vertex] (p\i) at (-\x,.68) {};
      \node[lab] at (-\x,1.00) {$p_{\i}$};
      \node[vertex] (q\i) at (-\x,-.68) {};
      \node[lab] at (-\x,-1.00) {$q_{\i}$};
      \node[vertex] (x\i) at (\x,-.68) {};
      \node[lab] at (\x,-1.00) {$x_{\i}$};
      \ifnum\i<4
        \node[vertex] (y\i) at (\x,.68) {};
        \node[lab] at (\x,1.00) {$y_{\i}$};
      \else
        \node[vertex] (y4) at (\x,0) {};
        \node[lab] at (1.38,-.16) {$y_4$};
      \fi}
  \end{scope}
  \foreach \sign/\idx/\first/\second/\topnode/\botnode in
    {-1/1/growthred/growthblue/p1/q1,1/2/growthblue/growthred/y1/x1}{
    \node[frag,rootboundary] (root) at (\sign*7.70,0) {};
    \node[frag] (a) at (\sign*6.54,0) {};
    \node[frag] (b) at (\sign*5.38,0) {};
    \node[agreement] at (\sign*7.70,-.14) {};
    \node[vertex] at (\sign*6.54,-.14) {};
    \node[vertex] at (\sign*5.38,-.14) {};
    \foreach \letter/\offset in {s/7.70,a/6.54,b/5.38}
      \node[lab] at (\sign*\offset,.16) {$\letter_{\idx}$};
    \draw[growth,\first] (root)--(a);
    \draw[growth,\second] (a)--(b);
    \draw[growth,\first] (b)--(\sign*4.59,0);
    \begin{scope}[yshift=\expandedrow]
      \node[agreement] (root) at (\sign*7.70,0) {};
      \node[lab] at (\sign*7.70,.32) {$s_{\idx}$};
      \node[vertex] (a) at (\sign*6.54,0) {};
      \node[vertex] (b) at (\sign*5.38,0) {};
      \node[lab] at (\sign*6.54,.32) {$a_{\idx}$};
      \node[lab] at (\sign*5.44,.32) {$b_{\idx}$};
      \draw[growth,\first] (root)--(a);
      \draw[growth,\second] (a)--(b);
      \draw[growth,\first] (b)--(\topnode);
      \draw[growth,\first] (b)--(\botnode);
    \end{scope}}
  \foreach \u/\v in {p1/p2,p3/p4,q1/q2,q3/q4,y2/y3,x2/x3}
    \draw[growth,growthblue] (\u)--(\v);
  \foreach \u/\v in {p2/p3,q2/q3,y1/y2,y3/y4,x1/x2,x3/x4}
    \draw[growth,growthred] (\u)--(\v);
  \draw[selectededge,growthblue] (p1)--(q1) (y4)--(x4) (p4)--(y3);
  \draw[selectededge,growthred] (q4)--(p4);
  \begin{scope}[yshift=\expandedrow]
    \node[switchset] at (-4.02,-1.81) {$U_1=\{a_1,b_1,q_1,q_2,q_3,q_4,p_4\}$};
    \node[switchset] at (4.02,-1.81) {$U_2=\{a_2,b_2,x_1,x_2,x_3,x_4,y_4,y_3\}$};
    \node[lab] at (0,-2.32) {(b) Switches in both colors};
  \end{scope}
\end{tikzpicture}
\caption{(a) The blue connection between the contact sets $\{p_4\}$ and
$\{y_3\}$ gives a breakthrough. (b) Arrows show growth and thick lines
show the connections selected for contractions and breakthrough.
Dashed rectangles enclose the fragments formed by the full contraction
(left) and the partial contraction (right). Teal shading indicates the nodes
switched in both colors.}
\label{fig:two-tree-switches}
\end{figure}
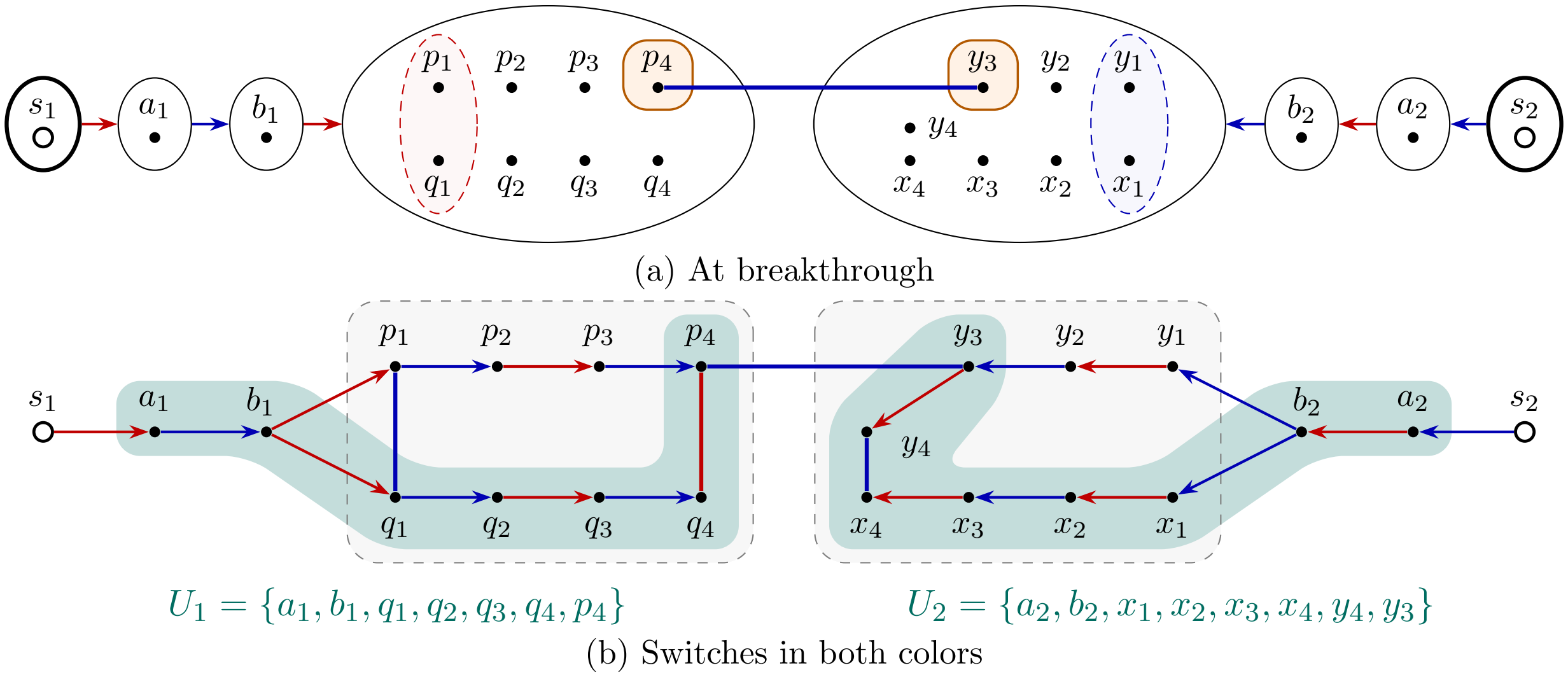

\emph{Example.}
Figure~\ref{fig:two-tree-switches} illustrates the construction on two
simple graphs with designated roots. We do not require these graphs to
arise from Euler tours. On the left, after a partial contraction at
$p_1q_1$, the children on $\{p_2\}$ and $\{q_2\}$ have different
growth levels. Thus $q_4p_4$ gives a full contraction. On the right
$x_4y_4$ gives a partial contraction since the children on $\{x_1\}$
and $\{y_1\}$ have equal growth levels.

The blue edge $p_4y_3$ gives a breakthrough. In the figure
$U_i\coloneqq Y_{k_i}^0\cap Y_{k_i}^1$ for all $i\in\{1,2\}$.
On the left, $k_1$ is the level at which the tipset $\{p_4\}$ dissolved.
Removing the inherited switches on the $p$-branch leaves just $p_4$ to
add to the switches on the $q$-branch. On the right, $k_2$ comes from
the dissolution of $\{y_3\}$. This time $y_3,y_4$ remain to be added
to the switches on the $x$-branch.

\emph{The order of the merges.}
For the proof it is convenient to follow one contraction one tipset
operation at a time. Mark the two ends of the selected connection.
Whenever a marked fragment is merged, transfer its mark to the new
fragment. Stop when the marks coincide.

Suppose the marks are on distinct fragments $\phi,\psi$, named so that
$g(\phi)\le g(\psi)$. If the inequality is strict, merge $\psi$ into its
parent, keeping the parent's growth level, tipsets and, for a non-root
parent, color. This dissolves
the tipset of $\psi$. In case of equality the two fragments are children
of the same parent. Merge them into one child and unite their tipsets.

Indeed, by Lemma~\ref{lem:growth-rank-order}, the growth levels decrease
strictly as we follow either branch towards the lowest common ancestor.
The only possible tie is between the first children on the two branches.
Each merge deletes one level from a branch or ends the contraction.
This gives exactly the order of Section~\ref{subsec:contractions}.
The selected connection stays fixed throughout.
Each merge retains the tips of the fragments of minimum growth level,
so the proof of Lemma~\ref{lem:growth-adjacency} applies after each merge.

\begin{lemma}\label{lem:inheritance}
After any search step, let $\phi$ be a reached fragment containing a
contact set of level $k$.
\begin{enumerate}
\item If $\phi$ is a root with agreement node $s$, both sets of $Y_k$
lie in $V_\phi$ and $Y_k^0\triangle Y_k^1=\{s\}$.
\item Otherwise let $\psi$ be the parent of $\phi$ in the search
forest and put $g\coloneqq g(\phi)$. Then $P_g$ is a
contact set of $\psi$ and
\[
   Y_k=Y_g\cup(U,U),\qquad U\cap(Y_g^0\cup Y_g^1)=\varnothing
\]
for a set $U\subseteq V_\phi$ containing at least one tip of $\phi$.
\end{enumerate}
Thus both sets of $Y_k$ lie along the path from the root to $\phi$ and
differ only at the tree's agreement node. For levels present before a
contraction, these conclusions hold after each merge.
\end{lemma}
\begin{proof}
By Corollary~\ref{cor:contact-basis} and Lemma~\ref{lem:rank-invariant},
the probe $P_k$ is a contact set of $\phi$. In (2),
Lemma~\ref{lem:forest-connections} gives a contact set of level $g$
in $\psi$, so the same argument applies to $P_g$.
The two formulas hold at initialization and growth by construction.
Iterating (2) up to the root gives the path assertion.

Consider a contraction. For levels present before the contraction,
both assertions persist after each merge. Indeed, when a child of growth level $g$ merges
into its parent, substitute the parent's formula for $Y_g$. If the
parent is a non-root, its tips are retained. When two children of growth level $g$ merge,
they inherit the same pair $Y_g$ and retain all their tips.

For the new level $k$, return to the notation for the two marked
fragments $\phi,\psi$ with $g(\phi)\le g(\psi)=b$. Order the selected
levels $i,j$ so that $P_i$ lies in $\phi$ and $P_j$ in $\psi$
(Lemma~\ref{lem:rank-invariant}). Applying (2) to $\psi$
just before the merge gives $Y_j=Y_b\cup(U,U)$. The path to $\phi$
avoids $\psi$, so neither set of $Y_i$ meets $U$. Hence
\begin{equation}\label{eq:merge-switches}
   Y_k=Y_i\cup(U,U),\qquad U\subseteq V_\psi .
\end{equation}
At the end of the contraction the merged fragment contains $P_k$, $P_i$
and $U$. The assertion for $Y_k$ now follows from that for $Y_i$.
\end{proof}

\subsection{Counting circuits in both colors}\label{subsec:counting-circuits}

\begingroup
\setlength{\abovedisplayskip}{7pt}\setlength{\belowdisplayskip}{7pt}
\setlength{\abovedisplayshortskip}{3pt}\setlength{\belowdisplayshortskip}{4pt}
Suppose a partial augmentation gives an Euler tour in one color and two
circuits in the other. At growth we switch at a new node in both colors.
This necessarily splits the tour. To keep the total at three circuits,
the switch in the other color must join the two circuits. Thus the
colors exchange roles.

It is convenient to count the circuits in both colors together. We want
three in total for a partial augmentation and two at breakthrough.
For a pair of switching sets $Y=(Y^0,Y^1)$, the Cohn--Lempel
equality (Lemma~\ref{lem:circuit-kernel}) gives $1+\dim\ker M_c[Y^c]$
circuits in color $c$. To study both kernels simultaneously, we use the
alternating bilinear form on $\mathcal V$ given by
\[
   \Omega(x,y)\coloneqq
   (x^0)^{\mathsf T} M_0 y^0+(x^1)^{\mathsf T} M_1 y^1 .
\]

\begin{definition}[Radical]\label{def:radical}
The \emph{radical} of a subspace $\mathcal L\subseteq\mathcal V$ is
\[
  \rad\mathcal L\coloneqq\{x\in\mathcal L:\Omega(x,y)=0\text{ for all }y\in\mathcal L\}.
\]
We call $\mathcal L$ \emph{nonsingular} if $\rad\mathcal L=\{0\}$.
\end{definition}

\phantomsection\label{not:switching-space}%
Write $\varepsilon_v^c$ for the unit vector at node $v$ in color $c$.
The \emph{switching space} of $Y$ is the coordinate subspace
$\mathcal V(Y)\coloneqq\langle\varepsilon_v^c:c\in\{0,1\},\ v\in Y^c\rangle$.
On this subspace the matrix of $\Omega$ is block diagonal with blocks
$M_0[Y^0]$ and $M_1[Y^1]$. Its kernel is $\rad\mathcal V(Y)$, so
\begin{equation}\label{eq:radical-count}
  c(T_0*Y^0)+c(T_1*Y^1)=2+\dim\rad\mathcal V(Y).
\end{equation}

The same form describes adjacency in the search graph. For two colored
sets $S^c,H^d$ we have
\[
  \Omega(\mathds{1}(S^c),\mathds{1}(H^d))=1
  \quad\Longleftrightarrow\quad
  c=d\ \text{and $S,H$ have odd adjacency in $\mathcal I_c$}.
\]
The following lemma extends Lemmas~\ref{lem:growth-adjacency} and~\ref{lem:selected-ranks}
to vectors in the contact spaces.

\begin{lemma}\label{lem:level-pairing}
\begin{enumerate}
\item Let $\phi$ be a non-root fragment of the search forest.
Put $g\coloneqq g(\phi)$, $c\coloneqq c(\phi)$ and $T\coloneqq T_\phi^c$.
For any vector $x$ supported on $V_\phi$ and any $y\in\mathcal C_g$,
\[
   \Omega(x,y)=
   \begin{cases}
     0 & \text{if $\ell(y)<g$,}\\
     x\cdot\mathds{1}(T^c) & \text{if $\ell(y)=g$.}
   \end{cases}
\]
\item Consider a connection of levels $i,j$ selected for contraction
or breakthrough. Let $x\in\mathcal C_i$ and $y\in\mathcal C_j$.
Suppose that at selection no fragment meets both supports. Then
\[
   \Omega(x,y)=1
   \quad\Longleftrightarrow\quad \ell(x)=i\ \text{and}\ \ell(y)=j .
\]
\end{enumerate}
\end{lemma}
\begin{proof}
For $1\le t\le m$, expand a vector $z\in\mathcal C_t$ in the probe
basis $\pi_1,\ldots,\pi_t$ (Corollary~\ref{cor:contact-basis}).
Then $\pi_t$ occurs exactly when $\ell(z)=t$.

For (1) expand $y$. Since $x$ is supported on $V_\phi$,
Lemma~\ref{lem:growth-adjacency} gives $\Omega(x,\pi_h)=0$ for all $h<g$
and $\Omega(x,\pi_g)=x\cdot\mathds{1}(T^c)$.

For (2) expand both vectors. Each probe lies in one fragment at selection.
If a vector vanishes on a fragment, the terms there sum to zero, so
there are none by linear independence. Thus the two expansions use disjoint families of
fragments. Since $P_i,P_j$ have the selected color
(Lemma~\ref{lem:rank-invariant}), Lemma~\ref{lem:selected-ranks} leaves
$\Omega(\pi_i,\pi_j)=1$ as the only possible nonzero term.
\end{proof}

\endgroup

\subsection{The Radical Invariant}\label{subsec:partial-radical}

\begingroup
\setlength{\abovedisplayskip}{5pt minus 2pt}\setlength{\belowdisplayskip}{5pt minus 2pt}
\setlength{\abovedisplayshortskip}{3pt}\setlength{\belowdisplayshortskip}{4pt}
\phantomsection\label{not:partial-spaces}%
For each partial augmentation $Y_k$, denote its switching space by
$\mathcal Y_k\coloneqq\mathcal V(Y_k)$.
By~\eqref{eq:radical-count}, $Y_k$ gives three circuits in total if and only if
$\dim\rad\mathcal Y_k=1$.

Suppose $\rad\mathcal Y_k=\langle q_k\rangle$ for a nonzero vector $q_k$.
Consider growth in color $c$ from the probe $P_k$ to an unreached
singleton $\{v\}$, as permitted by Corollary~\ref{cor:representatives}.
Then $\Omega(\pi_k,\varepsilon_v^c)=1$.

Switching at $v$ in both colors enlarges $\mathcal Y_k$ by the two unit
vectors $\varepsilon_v^0,\varepsilon_v^1$. In one color the switch splits
the Euler tour into two circuits. To keep the total at three, the switch
in the other color must join its two circuits. Thus the radical must move
from one color to the other. In particular, $q_k$ must leave the radical.
Since $q_k$ is already $\Omega$-orthogonal to $\mathcal Y_k$, it must
pair nontrivially with one of the two new unit vectors.

This suggests requiring $\ell(q_k)=k$.
Indeed, since $\mathcal C_{k-1}$ has codimension one in $\mathcal C_k$
over $\mathbb F_2$, we then have $q_k+\pi_k\in\mathcal C_{k-1}$.
The new child has growth level $k$, so by Lemma~\ref{lem:level-pairing}(1)
every vector in $\mathcal C_{k-1}$ pairs to zero with $\varepsilon_v^c$.
Hence
\[
   \Omega(q_k,\varepsilon_v^c)=\Omega(\pi_k,\varepsilon_v^c)=1.
\]
At breakthrough we shall use the same principle to pair the radical
generators of the two partial augmentations.

We shall prove the following invariant by induction on the search steps.

\begin{invariant}
For each tipset operation $k$ performed so far, there exists a nonzero
vector $q_k$ such that
\begin{equation}\label{eq:radical-invariant}
  \rad\mathcal Y_k=\langle q_k\rangle,\qquad \ell(q_k)=k.
\end{equation}
\end{invariant}

The vector $q_k$ has a simple interpretation. Suppose the invariant
holds and the two circuits occur in color $c$. Only the block
$M_c[Y_k^c]$ has a nonzero kernel. By Corollary~\ref{cor:common-nodes},
$q_k$ marks precisely the switched nodes where these two circuits meet
and is zero in the other color.

To see how the invariant helps at breakthrough, let $i,j$ be the contact
levels of the selected connection. We want to show that
$\mathcal Y_i\oplus\mathcal Y_j$ is nonsingular.
Assuming the invariant at both levels, we have $\ell(q_i)=i$ and $\ell(q_j)=j$.
Moreover, $q_i$ and $q_j$ are supported on different trees by
Lemma~\ref{lem:inheritance}. Applying Lemma~\ref{lem:level-pairing}(2)
with $x=q_i$ and $y=q_j$ gives
\[
  \Omega(q_i,q_j)=1.
\]
Suppose we could extend $q_i$ and $q_j$ to bases of their respective
switching spaces so that this was the only nonzero pairing between the
two bases. On either side the remaining basis vectors would span a
complement of the radical, hence a nonsingular subspace. Joining would
simply replace the two radical lines by a nonsingular plane.

The difficulty is that Lemma~\ref{lem:level-pairing}(2) applies to vectors
in $\mathcal C_i$ and $\mathcal C_j$, whereas the switching spaces
$\mathcal Y_i$ and $\mathcal Y_j$ may contain vectors of higher or even
infinite level. Indeed, if growth in color $c$ to a
node $v$ introduces level $k$, then $\varepsilon_v^c\in\mathcal Y_k$.
Yet $\{v\}$ is still a tipset of color $c$, so
$\varepsilon_v^c\notin\mathcal C_k$.

\begin{samepage}
We shall therefore first join the \emph{restricted switching spaces}
\[
  \mathcal R_k\coloneqq\mathcal Y_k\cap\mathcal C_k.
\]
Whenever the invariant holds at $k$, we have
\[
  \mathcal R_k=\langle q_k\rangle\oplus
  (\mathcal Y_k\cap\mathcal C_{k-1}).
\]
Thus we can complete $q_k$ to a basis of $\mathcal R_k$ using only
vectors of lower level. For $k=i,j$, Lemma~\ref{lem:level-pairing}(2)
now gives exactly the desired pairing between the two bases.
\end{samepage}

Restricting $\Omega$ from $\mathcal Y_k$ to $\mathcal R_k$ may introduce
new radical vectors. The next lemma describes the effect of imposing
a single equation of the form $\Omega(x,r)=0$.
Lemma~\ref{lem:tip-prefix} will put the tipset equations in this form.

\begin{lemma}\label{lem:radical-restriction}
Let $\Omega$ be an alternating bilinear form on a vector space $\mathcal L$
over an arbitrary field. For $r\in\mathcal L$, put
$\mathcal H\coloneqq\{x\in\mathcal L:\Omega(x,r)=0\}$. Then
\[
  \rad\mathcal H=\rad\mathcal L+\langle r\rangle .
\]
\end{lemma}
\begin{proof}
If $r\in\rad\mathcal L$, then $\mathcal H=\mathcal L$. Otherwise take
$u\in\mathcal L-\mathcal H$. Since $\rad\mathcal L\subseteq\mathcal H$
and $\mathcal L=\mathcal H\oplus\langle u\rangle$,
\[
   \rad\mathcal L=\{x\in\rad\mathcal H:\Omega(x,u)=0\}.
\]
Here $r\in\rad\mathcal H$ by alternation, and $\Omega(r,u)=-\Omega(u,r)\ne0$
gives $\rad\mathcal H=\rad\mathcal L\oplus\langle r\rangle$.
\end{proof}

By Lemma~\ref{lem:tipset-basis}, a vector $x\in\mathcal Y_k$ belongs
to $\mathcal R_k$ if and only if $x\cdot\mathds{1}(T^c)=0$
for every tipset $T^c$ present just after tipset operation $k$.
If $T\cap Y_k^c=\varnothing$, this equation holds identically on
$\mathcal Y_k$. We retain only the remaining equations.
Each retained tipset belongs to a reached non-root fragment.

In the search forest immediately after tipset operation $k$, let $H_k$
consist of the growth levels $g(\phi)$ of all non-root fragments $\phi$
satisfying $Y_k^c\cap T_\phi^c\ne\varnothing$ for some color $c$.
To express the retained tipset equations
in terms of $\Omega$, we shall use the \RadicalInvariant{} at the levels
in $H_k$.

A contraction can introduce several levels at once. To apply the
induction hypothesis, we must check that
every $h\in H_k$ was present before the step that introduced $k$.
The next lemma verifies this and gives the equations.

\begin{lemma}\label{lem:tip-prefix}
The fragments with retained tipsets have distinct growth levels,
all present before the step that introduced $k$. For each $b\in H_k$,
the equations at growth levels $h<b$ involve only coordinates of $Y_b$,
and those at $h\ge b$ involve only the remaining coordinates of $Y_k$.

Assume the \RadicalInvariant{} for all $h\in H_k$. For each retained
tipset $T^c$ in a fragment of growth level $h$, we have $q_h\in\mathcal R_k$ and
\begin{equation}\label{eq:prefix-functional}
  x\cdot\mathds{1}(T^c)=\Omega(x,q_h)\quad\text{for all }x\in\mathcal Y_k.
\end{equation}
\end{lemma}
\begin{proof}
At initialization no equations remain. At growth take the path from the
root to the new child. At a contraction let $\phi,\psi$ be the marked
fragments just before tipset operation $k$, with $g(\phi)\le g(\psi)$.
Take the path from the root to $\phi$. By Lemma~\ref{lem:inheritance},
$Y_k$ switches a tip in both colors in each non-root fragment on the path.
In~\eqref{eq:merge-switches} the tipset of $\psi$ dissolves or unites with that of $\phi$.

The growth levels in $H_k$ thus increase strictly along the path
(Lemma~\ref{lem:growth-rank-order}) and were present before the step.
For each $b\in H_k$, the switches strictly above the fragment of growth
level $b$ form $Y_b$. This separates the equations as claimed and gives
$\mathcal Y_h\subseteq\mathcal Y_b\subseteq\mathcal Y_k$ for all $h\in H_k$
with $h\le b$.

For each $h\in H_k$ we now have
$q_h\in\mathcal Y_h\cap\mathcal C_h\subseteq\mathcal R_k$.
Both sides of~\eqref{eq:prefix-functional} vanish on $\mathcal Y_h$,
since $Y_h$ avoids $T$ and $q_h\in\rad\mathcal Y_h$. On the remaining
fragments apply Lemma~\ref{lem:level-pairing}(1) with $\ell(q_h)=h$.
Only fragments of growth level $h$ contribute, giving $x\cdot\mathds{1}(T^c)$.
If tipset operation $k$ unites two tipsets at growth level $h$, both
contribute to this sum.
\end{proof}

\begin{lemma}\label{lem:old-tip-equation}
Suppose the \RadicalInvariant{} holds before a search step.
Let $k$ be any contact level introduced
by this step. Then the invariant holds at $k$ if
\begin{equation}\label{eq:old-tip-equation}
   \rad\mathcal Y_k\cap\mathcal C_{k-1}=\{0\}.
\end{equation}
\end{lemma}
\begin{proof}
By Lemma~\ref{lem:inheritance}, $Y_k$ makes an odd number of switches.
Hence the total number of circuits is odd by Lemma~\ref{lem:single-switch},
so $\rad\mathcal Y_k\ne\{0\}$ by~\eqref{eq:radical-count}.
By Lemma~\ref{lem:tip-prefix}, every vector $x\in\rad\mathcal Y_k$
satisfies the retained tipset equations $\Omega(x,q_h)=0$
for all $h\in H_k$. Hence
\[
   \rad\mathcal Y_k\subseteq\mathcal R_k\subseteq\mathcal C_k.
\]
Since $\mathcal C_{k-1}$ has codimension one in $\mathcal C_k$,
\eqref{eq:old-tip-equation} forces the radical to be a line of level $k$.
\end{proof}

At initialization, \eqref{eq:old-tip-equation} follows from
$\mathcal Y_k=\langle\pi_k\rangle$ and $\ell(\pi_k)=k$
(Corollary~\ref{cor:contact-basis}).

Suppose growth in color $d$ from a contact set of level $i$ to $\{v\}$
introduces level $k$. Take $x\in\rad\mathcal Y_k\cap\mathcal C_{k-1}$.
Both coordinates of $x$ at $v$ vanish since $v$ was unreached.
Thus $x\in\mathcal Y_i\subseteq\mathcal Y_k$, so
$x\in\rad\mathcal Y_i=\langle q_i\rangle$ by the induction hypothesis.
The new child has growth level $i$ and tipset $\{v\}$ in color $d$,
so Lemma~\ref{lem:level-pairing}(1) gives
$\Omega(q_i,\varepsilon_v^d)=1$. Since $\varepsilon_v^d\in\mathcal Y_k$,
this forces $x=0$.

It remains to verify~\eqref{eq:old-tip-equation} at contractions and to
show that breakthrough preserves both tours.

\subsection{Joining partial augmentations}\label{subsec:joining}

Let $i,j$ be the contact levels selected for contraction or breakthrough.
At breakthrough we join $Y_i$ and $Y_j$ directly.
At a contraction we first remove the inherited switches from one side.

In both cases we need the radicals of the restricted switching spaces.
Recall that in the forest just after tipset operation $k$, $H_k$ records
the growth levels of the non-root fragments in which $Y_k$ switches a tip.
The next lemma shows that when we restrict $\Omega$ from $\mathcal Y_k$ to $\mathcal R_k$,
each retained tipset equation contributes exactly one additional radical direction.

\begin{lemma}\label{lem:restricted-radical}
Suppose the \RadicalInvariant{} holds before a search step.
For each contact level $k$ already present, the set
$\{q_k\}\cup\{q_h:h\in H_k\}$ is a basis of $\rad\mathcal R_k$.
\end{lemma}
\begin{proof}
By Lemma~\ref{lem:tip-prefix}, the equations $\Omega(x,q_h)=0$ for all
$h\in H_k$ define $\mathcal R_k$ in $\mathcal Y_k$, and each $q_h$
lies in $\mathcal R_k$. The invariant gives $\rad\mathcal Y_k=\langle q_k\rangle$.
We impose the equations one at a time.
Lemma~\ref{lem:radical-restriction} then gives the claimed span.
Since $h<k$ for every $h\in H_k$, these vectors have distinct
levels. In any nonempty sum the largest level survives, proving linear
independence.
\end{proof}

We now examine how removing the inherited switches affects this basis.

\begin{lemma}\label{lem:remove-prefix}
Just before tipset operation $k$ of a contraction, let $\phi,\psi$ be the
marked fragments with $g(\phi)\le g(\psi)=b$. Order the selected contact levels
$i,j$ so that $P_i$ lies in $\phi$ and $P_j$ in $\psi$.
Let $U\subseteq V_\psi$ consist of the nodes in $\psi$ switched by $Y_j$ in both colors.
By Lemma~\ref{lem:inheritance}(2), $Y_j=Y_b\cup(U,U)$. Put
\[
   \mathcal Y'_j\coloneqq\mathcal V(U,U),\qquad
   \mathcal R'_j\coloneqq\mathcal Y'_j\cap\mathcal C_j,\qquad
   \mathcal Y_j=\mathcal Y_b\oplus\mathcal Y'_j.
\]
Assume the \RadicalInvariant{} at the time of selection.
The tipset equations at growth levels $h\in H_j$ with $h\ge b$ define
$\mathcal R'_j$ in $\mathcal Y'_j$.
The equation at growth level $b$ comes from the tipset of $\psi$ just before
the merge. Restricting $q_j$ and the vectors $q_h$ for $h\in H_j$,
$h>b$, to $U$ in both colors gives a basis of $\rad\mathcal R'_j$
and preserves their levels.
\end{lemma}
\begin{proof}
Fix a tip of $\psi$ in $U$ (Lemma~\ref{lem:inheritance}). Since $Y_j$
switches it in both colors, it was already reached just after tipset operation $j$.
A surviving tip keeps its fragment's growth level, so $b\in H_j$.
By Lemma~\ref{lem:tip-prefix}, restriction to $U$ in both colors retains
precisely the equations with $h\ge b$. By~\eqref{eq:prefix-functional}
and Lemma~\ref{lem:level-pairing}(1), the equation for $b$ is the tipset
equation of $\psi$ just before the merge.

We claim that imposing the additional equations
\[
  \Omega(x,q_h)=0\quad\text{for all }h\in H_b
\]
on $\mathcal R_j$ leaves precisely $\mathcal R_b\oplus\mathcal R'_j$.
Since $\ell(q_h)=h<b$ for all $h\in H_b$, these equations involve only
the coordinates of $Y_b$ by Lemma~\ref{lem:level-pairing}(1).
By~\eqref{eq:prefix-functional}, they require precisely that the restriction
of $x$ to these coordinates belong to $\mathcal R_b$.
Since $\mathcal R_b\subseteq\mathcal R_j$, the claim follows.
The two summands are $\Omega$-orthogonal by Lemma~\ref{lem:level-pairing}(1).

By Lemma~\ref{lem:restricted-radical}, the vectors $q_h$ for $h\in H_b$
together with $q_b$ form a basis of $\rad\mathcal R_b$. Since $b\in H_j$,
we also have $q_b\in\rad\mathcal R_j$. Applying
Lemma~\ref{lem:radical-restriction} successively gives
\[
  \rad\mathcal R_b\oplus\rad\mathcal R'_j
    =\rad\mathcal R_j+\rad\mathcal R_b.
\]
The sum on the right is not direct, since both radicals contain $q_b$.
Restriction to $U$ in both colors maps $\rad\mathcal R_j$ onto $\rad\mathcal R'_j$.
The basis vectors of level at most $b$ in Lemma~\ref{lem:restricted-radical}
lie in $\mathcal Y_b$ by Lemma~\ref{lem:tip-prefix} and vanish under this restriction.
The others lose only a summand in $\rad\mathcal R_b\subseteq\mathcal C_b$,
so their restrictions retain their distinct levels and form a basis.
\end{proof}

\begin{lemma}\label{lem:join-augmentations}
Let $i,j$ be the contact levels selected for contraction or breakthrough.
Assume the \RadicalInvariant{} at the time of selection.
At a contraction, \eqref{eq:old-tip-equation} holds for every new level $k$.
At breakthrough, $\mathcal Y_i\oplus\mathcal Y_j$ is nonsingular.
\end{lemma}
\begin{proof}
For each new level $k$ of a contraction, order $i,j$ as in
Lemma~\ref{lem:remove-prefix} for that merge.
At breakthrough put $\mathcal Y'_j\coloneqq\mathcal Y_j$ and
$\mathcal R'_j\coloneqq\mathcal R_j$. Consider a vector
$z\in\rad(\mathcal Y_i\oplus\mathcal Y'_j)$, requiring also
$z\in\mathcal C_{k-1}$ at a contraction. Since
$\mathcal Y_k=\mathcal Y_i\oplus\mathcal Y'_j$ in~\eqref{eq:merge-switches},
it suffices in both cases to prove $z=0$.

\emph{Joining the restricted switching spaces.}
Put $\mathcal R\coloneqq\mathcal R_i\oplus\mathcal R'_j$.
By Lemma~\ref{lem:inheritance}, the two sides use disjoint families of
fragments present at selection. At breakthrough they lie in different
trees. At a contraction the path to $\phi$ avoids $\psi$, and fragments
only merge.

The bases of $\rad\mathcal R_i$ and $\rad\mathcal R'_j$ from
Lemmas~\ref{lem:restricted-radical} and~\ref{lem:remove-prefix}
have highest levels $i$ and $j$, respectively. Since each step of the
contact flag increases the dimension by one, each side splits into
the line spanned by its highest-level basis vector and the subspace
of vectors of lower level. By Lemma~\ref{lem:level-pairing}(2), the two
lines span a nonsingular plane and each lower-level subspace is
$\Omega$-orthogonal to the opposite side. Thus deleting the two
highest-level vectors from the two bases gives a basis of $\rad\mathcal R$.

\emph{The remaining equations.}
By Lemma~\ref{lem:rank-invariant}, the remaining basis vectors have
distinct levels even across the two sides. Each basis vector $r_h$ of
level $h$ corresponds to the tipset equation at growth level $h$ on its side.
At a contraction the second side has one extra equation at growth level $b$.
It holds for $z$ since $z\in\mathcal C_{k-1}$ and the tipset of $\psi$
is still present just before the merge.

We shall show that removing the tipset equations corresponding to
the vectors $r_h$ eliminates the entire radical.
For each $r_h$ choose a unit vector $u_h$ on the support of its equation.
Applying Lemma~\ref{lem:level-pairing}(1) to the fragment of growth
level $t$ whose tipset gave the equation for $r_t$, we obtain
\[
   \Omega(r_t,u_t)=1,\qquad \Omega(r_h,u_t)=0\quad\text{for all }h<t.
\]
In increasing order of levels, the matrix $(\Omega(r_h,u_t))_{h,t}$
is lower triangular with ones on the diagonal.

Since the equations have disjoint supports, we can write
$z=x+\sum_h a_hu_h$ with $x\in\mathcal R$. Pairing with the vectors
$r_h$ gives $a_h=0$ for all $h$. Hence $z\in\mathcal R$ and therefore
$z\in\rad\mathcal R$. Pairing with the vectors $u_h$ now gives $z=0$.
\end{proof}

\begin{proof}[Proof of Theorem~\ref{thm:breakthrough}]
Section~\ref{subsec:partial-radical} verifies~\eqref{eq:old-tip-equation}
at initialization and growth, and Lemma~\ref{lem:join-augmentations}
verifies it at contractions. Thus Lemma~\ref{lem:old-tip-equation}
gives the \RadicalInvariant{} by induction.
At breakthrough, Lemma~\ref{lem:join-augmentations} and~\eqref{eq:radical-count}
give two circuits in total for the switches~\eqref{eq:join-switches},
hence one in each color. By Lemma~\ref{lem:inheritance},
$X_0\triangle X_1=\{s_1,s_2\}$, so Lemma~\ref{lem:two-tour-switching}
gives the agreement set $A-\{s_1,s_2\}$.
\end{proof}

\endgroup

\clearpage
\section{Exhaustion: optimality certificate}\label{sec:exhaustion}

Fix the Euler tours $T_0,T_1$ at exhaustion. Let $A$ be their agreement
set, $D\coloneqq V-A$ their disagreement set and $U$ the set of unreached
nodes. We seek a sequence of head switches attaining $|A|$
in~\eqref{eq:directed-minmax}. By weak duality (Lemma~\ref{lem:weak-duality})
this will prove that the two tours are optimal.

We first show that the components of $\mathcal I_0[U]$ and
$\mathcal I_1[U]$ give the same partition of $U$. We then switch
pairings in the two tours to obtain a common transition system.
Its circuits tell us how to separate the reached fragments and the
components on $U$ by head switches. Finally we split each even
component into two odd ones. The argument is independent of the
search strategy.

\subsection{Markings across fragments}\label{subsec:connections-parity}

For a binary circulation $y$, let $x_c\coloneqq\Delta_{T_c}(y)$ be its
marking along the tour $T_c$ for all $c\in\{0,1\}$. Since $T_{\bar c}=T_c*D$,
equation~\eqref{eq:switch-marking} gives
\begin{equation}\label{eq:two-markings}
  x_{\bar c}[A]=x_c[A],\qquad x_{\bar c}[D]=(M_c x_c)[D].
\end{equation}
By Lemma~\ref{lem:circulation-kernel} we may prescribe either marking.
Equation~\eqref{eq:two-markings} then determines the other. This is the
change of variables in \emph{principal pivoting} on
$D$~\cite[Section~2.1]{GIM2003}.

If we mark a contact set in one tour, which nodes outside its
fragment are marked in the other?

\begin{corollary}\label{lem:exhaustion-parity}
Let $S^c$ be a contact set of a fragment $\phi$. Put $x_c\coloneqq\mathds{1}(S)$.
For each fragment $\psi\ne\phi$,
\[
  \{v\in V_\psi:(x_{\bar c})_v=1\}
   =N_{\mathcal I_c}^{\mathrm{odd}}(S)\cap V_\psi
   \in\{\varnothing,T_\psi^c\}.
\]
If $\phi$ is reached, no node of $U$ is marked by $x_{\bar c}$.
\end{corollary}
\begin{proof}
At exhaustion no eligible connection leaves $S^c$, so the minimum
level in Lemma~\ref{lem:outside-tipsets} is infinite.
Thus $N_{\mathcal I_c}^{\mathrm{odd}}(S)-V_\phi$ is a union
of tipsets of color $c$ by Corollary~\ref{cor:space-membership}.
All tips lie in $D$, so~\eqref{eq:two-markings} gives the stated marks.
If $\phi$ is reached, a mark in $U$ would allow growth.
\end{proof}

Let $\phi$ be a child of a fragment $\psi$ and put $c\coloneqq c(\phi)$.
By Lemma~\ref{lem:forest-connections} some contact set $H^c$ of $\psi$
has odd adjacency to a tip of $\phi$. By Corollary~\ref{lem:exhaustion-parity},
\begin{equation}\label{eq:parent-marks}
  N_{\mathcal I_c}^{\mathrm{odd}}(H)\cap V_\phi=T_\phi^c.
\end{equation}

To count the circuits of $T_c*V_\phi$, we need the kernel of
$M_c[V_\phi]$. When can we ignore the marks outside $V_\phi$
in~\eqref{eq:two-markings}?
\phantomsection\label{not:admissible-marking}%
Call a marking $x_c$ \emph{admissible} if it marks an even number of
tips of color $c$ in each reached fragment. There is no restriction
on the marks in $U$.

\begin{lemma}\label{lem:local-marks}
For every binary circulation $y$, the marking $x_0$ is admissible
if and only if $x_1$ is admissible.

Fix a color $c$ and let $F$ be either $U$ or the nodeset $V_\phi$ of a
reached fragment $\phi$ with $T_\phi^c=\varnothing$. Put $Z\coloneqq F\cap D$.
If $x_c$ is admissible, then
\begin{equation}\label{eq:local-marks}
  x_{\bar c}[Z]=M_c[Z,F]\,x_c[F].
\end{equation}
\end{lemma}
\begin{proof}
We first prove~\eqref{eq:local-marks}. Each singleton in $F$ is a
contact set in color $c$. In each reached fragment outside $F$ the
nodes marked by $x_c$ form a contact set in color $c$ or the empty
set. By exhaustion each singleton in $F$ has even adjacency to
these marks. For $F=V_\phi$ no edge of $\mathcal I_c$ joins $F$ to
$U$ either. Thus the terms from $V-F$ in~\eqref{eq:two-markings} cancel.

For each reached fragment $\phi$ we show that if $x_c$ is admissible,
then $x_{\bar c}$ marks an even number of tips in $T_\phi^{\bar c}$.
We induct on the depth of $\phi$ in the search forest for both colors
simultaneously.

The assertion is automatic if $T_\phi^{\bar c}=\varnothing$, in
particular at a root. Otherwise put $F\coloneqq V_\phi$ and let
$p\coloneqq\mathds{1}(T_\phi^{\bar c})$ be the tip indicator on $F$.
Since $F\subseteq D$ and $T_\phi^c=\varnothing$, equation~\eqref{eq:local-marks}
and symmetry give
\[
  p^{\mathsf T}x_{\bar c}[F]=p^{\mathsf T}M_c[F]x_c[F]=(M_c[F]p)^{\mathsf T}x_c[F].
\]
It suffices to show that $M_c[F]p=0$.

Choose a contact set $H^{\bar c}$ of the parent of $\phi$ as
in~\eqref{eq:parent-marks}. Prescribe the marking
$x'_{\bar c}\coloneqq\mathds{1}(H)$ of an auxiliary circulation.
It is admissible, so by induction the other marking $x'_c$ satisfies
the parity condition at the parent. Outside the parent it marks no
tips of color $c$ by Corollary~\ref{lem:exhaustion-parity}. Thus
$x'_c$ is admissible. By~\eqref{eq:parent-marks}, $x'_c[F]=p$,
so~\eqref{eq:local-marks} gives $M_c[F]p=x'_{\bar c}[F]=0$.
\end{proof}

\begin{corollary}\label{cor:local-kernels}
Let $\phi$ be a non-root fragment of the search forest with
$T_\phi^c=\varnothing$. Then
\[
  \ker M_c[V_\phi]=\langle\mathds{1}(T_\phi^{\bar c})\rangle .
\]
For $Z=U$ or $Z=V_\psi-\{r\}$, where $\psi$ is a root fragment
with agreement node $r$, we have $M_0[Z]M_1[Z]=I$.
\end{corollary}
\begin{proof}
By Lemmas~\ref{lem:circulation-kernel} and~\ref{lem:local-marks}
we may prescribe any admissible marking on either tour and obtain
an admissible marking on the other. Put $F\coloneqq V_\phi$ and let
$p\coloneqq\mathds{1}(T_\phi^{\bar c})$ be the tip indicator on $F$.
Then $x_c[F]$ ranges over $\mathbb F_2^F$ and $x_{\bar c}[F]$ over
$\langle p\rangle^\perp$, since each such restriction extends by zeros
to an admissible marking.
Thus~\eqref{eq:local-marks} gives
$\operatorname{im}M_c[F]=\langle p\rangle^\perp$, and symmetry gives
the kernel.

For either choice of $Z$, any marking $x_1$ supported on $Z$ is
admissible. Both markings vanish on $A$ by
\eqref{eq:two-markings}. Applying~\eqref{eq:local-marks} in both
directions gives $x_1[Z]=M_0[Z]M_1[Z]x_1[Z]$.
\end{proof}

\subsection{Connectivity and parity}\label{subsec:exhaustion-structure}

For a reached fragment $\phi$ we want to prove that $\mathcal I_c[V_\phi]$
is connected whenever $T_\phi^c=\varnothing$. We first prove a weaker statement
valid throughout the search, with a color that can depend on the cut.

\begin{lemma}\label{lem:fragment-cut}
Partition the nodeset $V_\phi$ of a reached fragment $\phi$ into two
nonempty sets. For some color $c$ there are contact sets $S^c,H^c$ of
$\phi$, one on each side, with odd adjacency in $\mathcal I_c$.
\end{lemma}
\begin{proof}
Consider the first contraction merging nodes from both sides.
Just before it, each fragment to be merged lies on one side,
since fragments never split. These fragments form a forest path in
a full contraction and two paths joined by the selected connection
in a partial contraction.

If the selected connection crosses the cut, it gives the required
contact sets. Otherwise a forest edge crosses the cut. Let $\psi$
be its child and put $c\coloneqq c(\psi)$. By
Lemma~\ref{lem:forest-connections}, a contact set of its parent in
color $c$ has odd adjacency to a tip $v\in T_\psi^c$. As parent and
child merge, $T_\psi^c$ dissolves and $\{v\}$ becomes a contact set
in color $c$. In both cases later contractions preserve the two contact sets.
\end{proof}

\begin{lemma}\label{lem:exhausted-fragments}
At exhaustion the following properties hold.
\begin{enumerate}
\setlength{\itemsep}{2pt}\setlength{\parsep}{0pt}\setlength{\topsep}{3pt}
\item For a reached fragment $\phi$ with $T_\phi^c=\varnothing$,
$\mathcal I_c[V_\phi]$ is connected and has odd order. Its unique nonempty
kernel set contains the agreement node if $\phi$ is a root and equals
$T_\phi^{\bar c}$ otherwise.
\item The graphs $\mathcal I_0[U]$ and $\mathcal I_1[U]$ give the same
partition of $U$ into components. Each component has even order and
no nonempty kernel set in either color.
\end{enumerate}
\end{lemma}
\begin{proof}
\emph{Reached fragments.}
Fix a reached fragment $\phi$ and a color $c$ as in (1). Put $F\coloneqq V_\phi$.
Every principal submatrix of $M_c$ is alternating and hence has
even rank. Its order and nullity therefore have the same parity.

For a non-root fragment, Corollary~\ref{cor:local-kernels} gives the
kernel and hence odd order. For a root fragment with agreement node
$r$, the same corollary gives a nonsingular submatrix on
$F-\{r\}$. Thus $|F|$ is odd and the nullity of $M_c[F]$ is
at most one, hence exactly one.
Its nonzero kernel vector has entry one at $r$, since otherwise
its restriction to $F-\{r\}$ would be a nonzero kernel vector there.

\emph{Connectivity.}
Suppose $\mathcal I_c[F]$ is disconnected. As $M_c[F]$ has nullity one, just
one component has a singular adjacency matrix. In a root fragment
this component contains the agreement node. Take the nodeset $B$
of any other component. Then $B\subseteq D$ and $M_c[B]$ is nonsingular.

Apply Lemma~\ref{lem:fragment-cut} to the cut between $B$ and $F-B$.
No edge of color $c$ crosses it, so we obtain contact sets
$S^{\bar c}$ and $H^{\bar c}$ with $S\subseteq F-B$ and $H\subseteq B$
having odd adjacency in $\mathcal I_{\bar c}$. Prescribe the admissible
marking $x_{\bar c}\coloneqq\mathds{1}(S)$. By Lemma~\ref{lem:local-marks},
$x_c$ is admissible and
\[
  0=x_{\bar c}[B]=M_c[B,F]x_c[F]=M_c[B]x_c[B].
\]
Thus $x_c[B]=0$. But $B\subseteq D$, so by~\eqref{eq:two-markings}
the odd adjacency of $S$ and $H$ gives
$\sum_{v\in H}(x_c)_v=1$, a contradiction.

\emph{Unreached nodes.}
By Corollary~\ref{cor:local-kernels}, $M_0[U]M_1[U]=I$.
The inverse of a block diagonal matrix has the same block structure,
so no blue edge joins distinct red components. Interchanging the
colors gives the same component partition. On each component both
matrices are nonsingular, so its order is even.
\end{proof}

\subsection{Parts and a common transition system}\label{subsec:parts-common-system}
\begingroup
\setlength{\abovedisplayskip}{5pt}\setlength{\belowdisplayskip}{5pt}
\setlength{\abovedisplayshortskip}{3pt}\setlength{\belowdisplayshortskip}{4pt}
\setlength{\intextsep}{7pt}

We use the partition of $V$ given by Lemma~\ref{lem:exhausted-fragments}.
\begin{itemize}
\setlength{\itemsep}{2pt}\setlength{\parsep}{0pt}\setlength{\topsep}{3pt}
\item The \emph{odd parts} are the nodesets $V_\phi$ of reached fragments.
They inherit the tips and the parent relation from the search forest.
A root fragment gives a \emph{root part}.
\item The \emph{even parts} are the nodesets of the components of
$\mathcal I_0[U]$, equivalently of $\mathcal I_1[U]$.
\end{itemize}

For each non-root odd part $P=V_\phi$, we shall switch all its nodes
in the tour $T_c$ for which $T_\phi^c=\varnothing$. In this color
$\mathcal I_c[P]$ is connected and the tips of $\phi$ form its unique
nonempty kernel set. We call $c$ the \emph{color} of the part $P$.
Thus a red part has blue tips and a blue part has red tips.
Root parts and even parts are colorless.

Switch all nodes of the even parts in $T_1$. In each root part switch
all nodes in $T_0$ and just the agreement node in $T_1$. Thus the sets
of nodes switched in $T_0$ and $T_1$ are
\[
 Y_0\coloneqq \bigcup_{P\text{ root or red}}P,\qquad
 Y_1\coloneqq A\cup U\cup\bigcup_{P\text{ blue}}P.
\]
Since $Y_0\triangle Y_1=D$, Lemma~\ref{lem:two-tour-switching} gives
the \emph{common transition system}
\[
 T\coloneqq T_0*Y_0=T_1*Y_1.
\]

To count the circuits of $T$, observe that no edge of $\mathcal I_c$
joins distinct parts that are each colorless or of color $c$.
Indeed, all singletons in these parts are contact sets in color $c$.
If either part is odd, such an edge would be eligible. Two even parts
lie in distinct components of $\mathcal I_c[U]$.

\filbreak
\begin{lemma}\label{lem:common-system-count}
If $f$ is the number of odd parts, then $2c(T)=f+|A|+2$.
\end{lemma}
\begin{proof}
Both matrices $M_c[Y_c]$ are block diagonal by parts.
By Lemma~\ref{lem:exhausted-fragments}, each non-root odd part
contributes one to the nullity in its color. Each root part contributes
one in each color, with all its nodes switched in red and just the
agreement node in blue. The even parts contribute zero.
Adding the two Cohn--Lempel equalities (Lemma~\ref{lem:circuit-kernel})
gives
\[
  2(c(T)-1)=\dim\ker M_0[Y_0]+\dim\ker M_1[Y_1]
           =(f-|A|)+2|A|=f+|A|.
  \qedhere
\]
\end{proof}

To \emph{contract the parts}, identify the nodes of each part and
discard its internal arcs (Figure~\ref{fig:common-system-parts}).

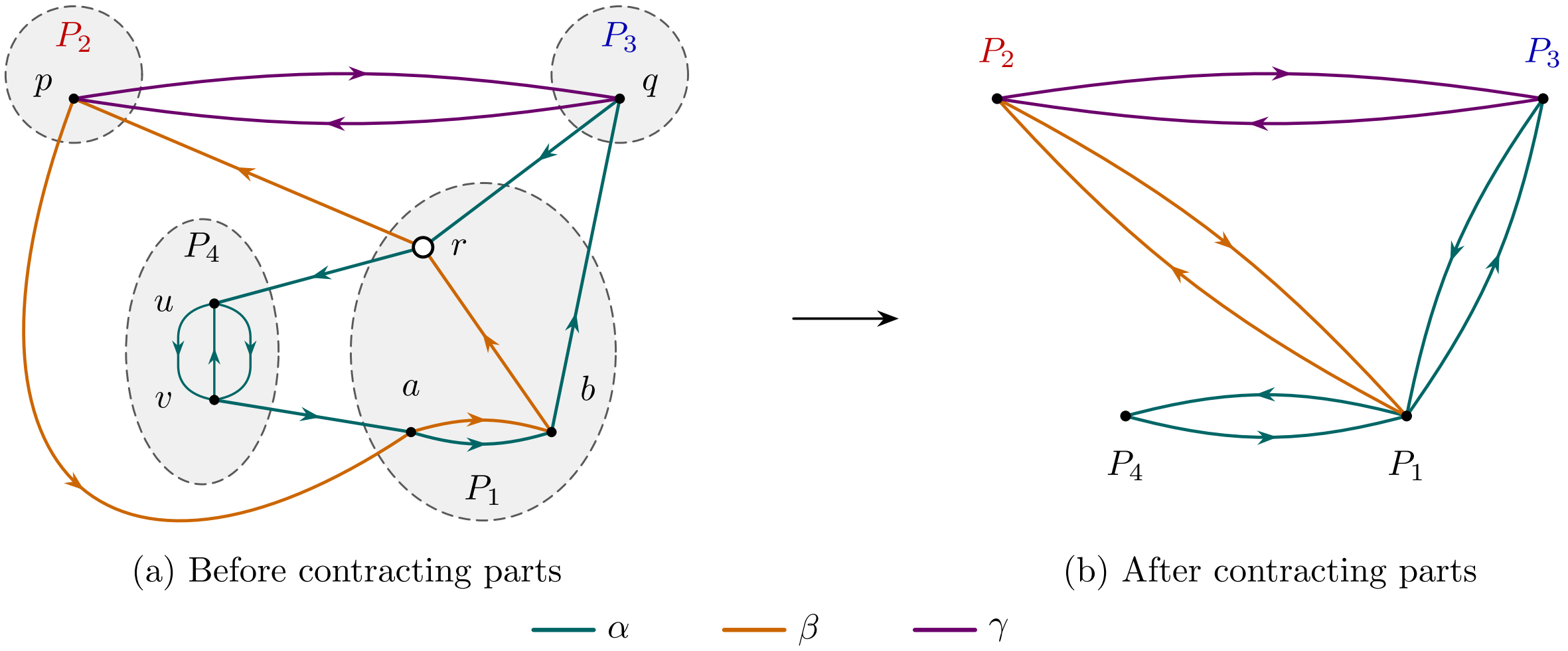
\begin{figure}[!htb]
\centering
\begin{tikzpicture}[font=\small,>=Stealth,line cap=round,line join=round,
  part/.style={draw=black!65,fill=black!6,line width=.55pt,
    dash pattern=on 3pt off 2pt},
  markat/.store in=\cactusArrowPosition,markat=.54,
  circuit/.style={line width=.9pt,postaction={decorate},
    decoration={markings,mark=at position \cactusArrowPosition with
      {\arrow{Stealth[length=2mm,width=1.4mm]}}}},
  uv/.style={draw=teal!80!black,line width=.65pt,postaction={decorate},
    decoration={markings,mark=at position .54 with
      {\arrow{Stealth[length=1.65mm,width=1.2mm]}}}},
  ca/.style={circuit,draw=teal!80!black},
  cb/.style={circuit,draw=orange!80!black},
  cc/.style={circuit,draw=violet!85!black}]
\begin{scope}[scale=.8]
  \draw[part] (1.7,-1.1) ellipse[x radius=1.65,y radius=2.1];
  \draw[part] (-3.4,2.35) ellipse[x radius=.85,y radius=.85];
  \draw[part] (3.4,2.35) ellipse[x radius=.85,y radius=.85];
  \draw[part] (-1.8,-1.1) ellipse[x radius=.95,y radius=1.65];
  \node at (1.7,-2.82) {$P_1$};
  \node[text=red!75!black] at (-3.4,2.82) {$P_2$};
  \node[text=blue!70!black] at (3.4,2.82) {$P_3$};
  \node at (-1.8,.2) {$P_4$};
  \coordinate (r) at (.95,.2);
  \coordinate (a) at (.8,-2.1);
  \coordinate (b) at (2.55,-2.1);
  \coordinate (p) at (-3.4,2.05);
  \coordinate (q) at (3.4,2.05);
  \coordinate (u) at (-1.65,-.5);
  \coordinate (v) at (-1.65,-1.7);
  \draw[ca] (r)--(u);
  \draw[uv] (u) .. controls (-1.95,-.55) and (-2.1,-.7) .. (-2.1,-.925)
    --(-2.1,-1.275) .. controls (-2.1,-1.5) and (-1.95,-1.65) .. (v);
  \draw[uv] (v)--(u);
  \draw[uv] (u) .. controls (-1.35,-.55) and (-1.2,-.7) .. (-1.2,-.925)
    --(-1.2,-1.275) .. controls (-1.2,-1.5) and (-1.35,-1.65) .. (v);
  \draw[ca] (v)--(a);
  \draw[ca] (a) to[bend right=17] (b);
  \draw[markat=.36,ca] (b)--(q);
  \draw[markat=.42,ca] (q)--(r);
  \draw[cb] (a) to[bend left=17] (b);
  \draw[cb] (b)--(r);
  \draw[cb] (r)--(p);
  \draw[cb] (p) .. controls (-5.2,-2.7) and (-2.9,-4.6) .. (a);
  \draw[cc] (p) to[bend left=9] (q);
  \draw[cc] (q) to[bend left=9] (p);
  \node[agreement] at (r) {};
  \foreach \vtx in {a,b,p,q,u,v}{\fill (\vtx) circle[radius=1.8pt];}
  \node[right=4pt] at (r) {$r$};
  \node at (.8,-1.55) {$a$};
  \node at (3,-1.55) {$b$};
  \node at (-2.28,-.5) {$u$};
  \node at (-2.28,-1.7) {$v$};
  \node at (-3.78,2.21) {$p$};
  \node at (3.78,2.21) {$q$};
  \node at (0,-3.85) {(a) Before contracting parts};
\end{scope}
\draw[->,line width=.7pt] (4.45,-.55)--(5.5,-.55);
\begin{scope}[xshift=9.2cm,scale=.8]
  \coordinate (p1) at (1.7,-1.9);
  \coordinate (p2) at (-3.4,2.05);
  \coordinate (p3) at (3.4,2.05);
  \coordinate (p4) at (-1.8,-1.9);
  \draw[ca] (p1) to[bend right=15] (p4);
  \draw[ca] (p4) to[bend right=15] (p1);
  \draw[ca] (p1) to[bend right=12] (p3);
  \draw[ca] (p3) to[bend right=12] (p1);
  \draw[cb] (p1) to[bend left=10] (p2);
  \draw[cb] (p2) to[bend left=10] (p1);
  \draw[cc] (p2) to[bend left=9] (p3);
  \draw[cc] (p3) to[bend left=9] (p2);
  \foreach \vtx in {p1,p2,p3,p4}{\fill (\vtx) circle[radius=1.9pt];}
  \node[below=6pt] at (p1) {$P_1$};
  \node[above=5pt,text=red!75!black] at (p2) {$P_2$};
  \node[above=5pt,text=blue!70!black] at (p3) {$P_3$};
  \node[below=6pt] at (p4) {$P_4$};
  \node at (0,-3.85) {(b) After contracting parts};
\end{scope}
\begin{scope}[xshift=-.24cm,yshift=-3.65cm]
  \draw[teal!80!black,line width=1.2pt] (2.1,0)--(2.7,0);
  \node[right] at (2.7,0) {$\alpha$};
  \draw[orange!80!black,line width=1.2pt] (4,0)--(4.6,0);
  \node[right] at (4.6,0) {$\beta$};
  \draw[violet!85!black,line width=1.2pt] (5.9,0)--(6.5,0);
  \node[right] at (6.5,0) {$\gamma$};
\end{scope}
\end{tikzpicture}
\caption{The root part $P_1=V_\phi$ contains the agreement node $r$.
The part $P_2=V_\psi$ is red, $P_3=V_\chi$ is blue and $P_4$ is even.
Here $|A|=1$ and $f=3$ give the three circuits $\alpha,\beta,\gamma$.}
\label{fig:common-system-parts}
\end{figure}
\endgroup
\subsection{Interlacement of parts}\label{subsec:cactus-tours}

Two distinct parts $P,Q$ \emph{interlace} on a circuit if four visits
occur in cyclic order $P,Q,P,Q$. We count the circuits of $T$ meeting
each part and show that no two parts interlace on any of them.

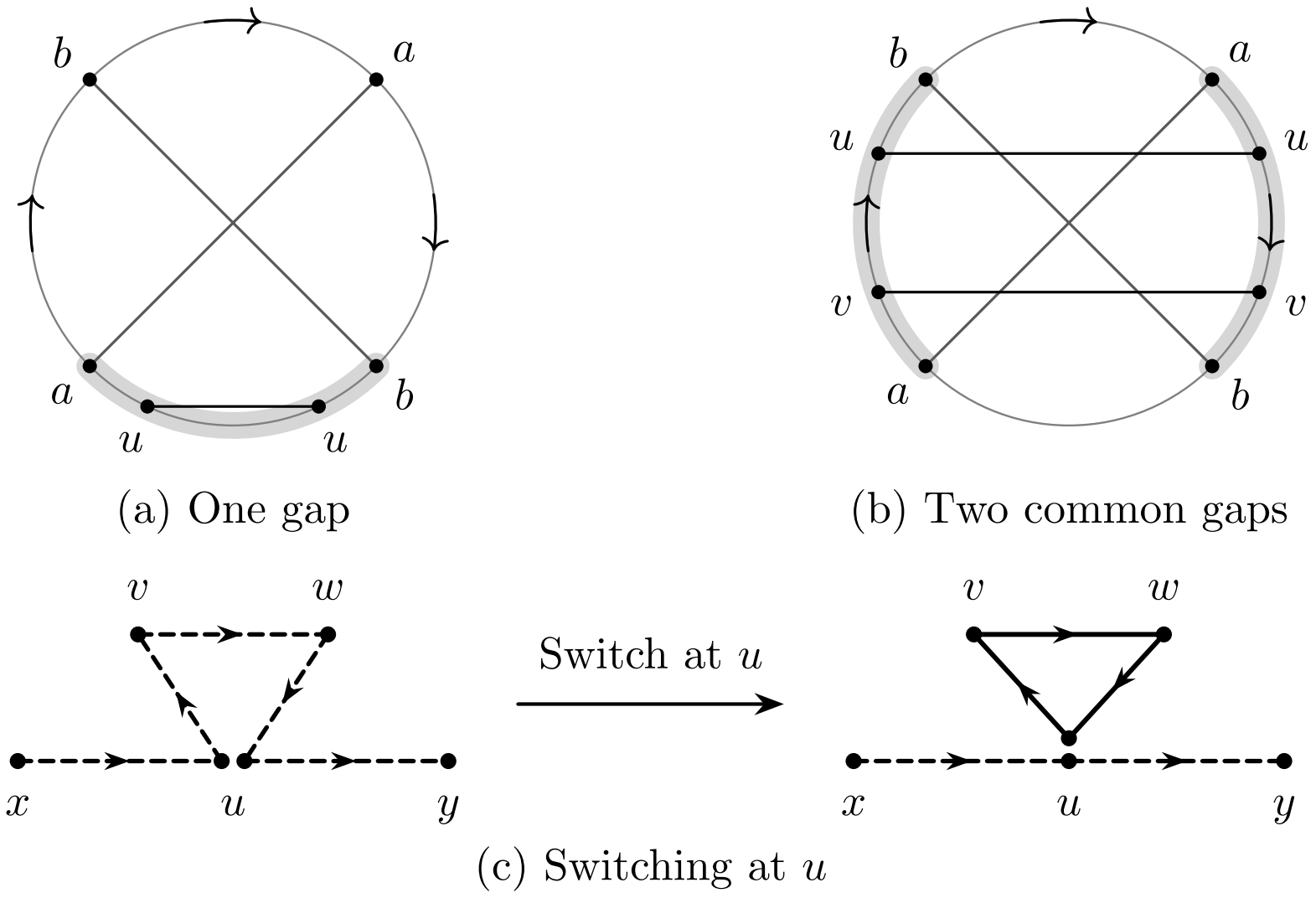
\begin{figure}[!htb]
\centering
\begin{tikzpicture}[font=\small,line cap=round,line join=round,
  edge/.style={postaction={decorate},
    decoration={markings,mark=at position .55 with
      {\arrow{Stealth[length=2mm,width=1.4mm]}}}}]
\foreach \shift/\start/\finish in {0/-45/-135,6.6/45/-45,6.6/135/225}{
  \draw[xshift=\shift cm,black!16,line width=6pt]
    (\start:1.6) arc[start angle=\start,end angle=\finish,radius=1.6];}
\foreach \shift in {0,6.6}{
  \begin{scope}[xshift=\shift cm]
    \draw[black!50,line width=.45pt] (0,0) circle[radius=1.6];
    \draw[black!65,line width=.6pt] (135:1.6)--(-45:1.6) (45:1.6)--(225:1.6);
    \foreach \angle/\lab in {135/b,45/a,-45/b,225/a}{
      \fill (\angle:1.6) circle[radius=1.6pt];
      \node at (\angle:1.91) {$\lab$};
    }
    \foreach \start/\finish in {98/82,8/-8,188/172}
      \draw[->,line width=.6pt] (\start:1.6)
        arc[start angle=\start,end angle=\finish,radius=1.6];
  \end{scope}}
\draw[line width=.6pt] (-65:1.6)--(-115:1.6);
\foreach \angle in {-65,-115}{
  \fill (\angle:1.6) circle[radius=1.6pt];
  \node at (\angle:1.91) {$u$};
}
\node at (0,-2.28) {(a) One gap};
\begin{scope}[xshift=6.6cm]
  \draw[line width=.6pt] (20:1.6)--(160:1.6) (-20:1.6)--(200:1.6);
  \foreach \angle/\lab in {20/u,160/u,-20/v,200/v}{
    \fill (\angle:1.6) circle[radius=1.6pt];
    \node at (\angle:1.91) {$\lab$};
  }
  \node at (0,-2.28) {(b) Two common gaps};
\end{scope}
\foreach \shift/\after in {-1.7/0,4.9/1}{
\begin{scope}[xshift=\shift cm,yshift=-4.25cm]
  \coordinate (x) at (0,0); \coordinate (u) at (1.7,0);
  \ifnum\after=0
    \coordinate (u1) at (1.61,0);
    \coordinate (u2) at (1.79,0);
    \coordinate (ul) at (u1); \coordinate (ur) at (u2);
  \else
    \coordinate (u1) at (1.7,0);
    \coordinate (u2) at (1.7,.18);
    \coordinate (ul) at (u1); \coordinate (ur) at (u1);
  \fi
  \coordinate (y) at (3.4,0); \coordinate (v) at (.95,1);
  \coordinate (w) at (2.45,1);
  \draw[edge,black,dash pattern=on 3pt off 2pt,line width=1pt] (x)--(ul);
  \draw[edge,black,dash pattern=on 3pt off 2pt,line width=1pt] (ur)--(y);
  \ifnum\after=0
    \foreach \i/\j in {u1/v,v/w,w/u2}\draw[edge,black,dash pattern=on 3pt off 2pt,line width=1pt] (\i)--(\j);
  \else
    \foreach \i/\j in {u2/v,v/w,w/u2}\draw[edge,black,line width=1.1pt] (\i)--(\j);
  \fi
  \foreach \name in {x,u1,u2,y,v,w}\fill (\name) circle[radius=1.8pt];
  \foreach \name in {x,u,y}\node[below=4pt] at (\name) {$\name$};
  \foreach \name in {v,w}\node[above=4pt] at (\name) {$\name$};
\end{scope}}
\draw[>=Stealth,->,line width=.8pt] (2.25,-3.8)--(4.35,-3.8)
  node[midway,above=4pt] {Switch at $u$};
\node at (3.3,-5.1) {(c) Switching at $u$};
\end{tikzpicture}
\caption{Gray arcs mark gaps of $P=\{a,b\}$ in (a) and (b).
In (b), $u$ and $v$ have the same neighbors in $P$.
In (c), the two dots at $u$ represent its two pairs of arcs.
Switching at $u$ leaves the dashed trail from $x$ to $y$
and a separate circuit through $u,v,w$.}
\label{fig:cactus-gaps}
\end{figure}

\emph{Restrictions and gaps.}
Let $C$ be a circuit and $P$ a nodeset it meets. Deleting all visits
outside $P$ from the cyclic word of $C$ gives the \emph{restriction}
$C|_P$. A \emph{gap} of $P$ is the trail of $C$ between two successive
visits to $P$ (Figure~\ref{fig:cactus-gaps}). It becomes a single arc of
$C|_P$. Visits in a gap exclude its ends.
To follow a visit through a switch of pairings, we identify it by
its incoming arc.

\begin{lemma}\label{lem:tour-gaps}
Let $R$ be an Euler tour and $P$ a nonempty nodeset with
$\mathcal I(R)[P]$ connected.
\begin{enumerate}
\setlength{\itemsep}{2pt}\setlength{\parsep}{0pt}\setlength{\topsep}{3pt}
\item Let $Q$ be a nodeset disjoint from $P$ with $\mathcal I(R)[Q]$ connected.
If no edge joins $Q$ to $P$ in $\mathcal I(R)$, all visits to $Q$ lie in one gap of $P$.
\item If nodes $u,v$ outside $P$ have the same neighbors in $P$
and one visit each in a common gap, their other visits also share a gap.
\item Let $S$ be a nodeset with no edge of $\mathcal I(R)$ joining
$S\setminus P$ to $P$. In $R*S$ the arcs of each gap form a trail
between its ends and possibly some circuits avoiding $P$.
Replacing the trails by single arcs in the circuits meeting $P$
gives the circuits of $(R|_P)*(S\cap P)$.
\end{enumerate}
\end{lemma}
\begin{proof}
Starting at a fixed gap, label each gap by the set of nodes of $P$
visited an odd number of times on the way to it. Between distinct
gaps with the same label, each node of $P$ would occur twice or
not at all. The nodes occurring twice would form a nonempty proper
subset of $P$ with no neighbors in the rest of $P$, contradicting
connectivity. Thus distinct gaps have distinct labels.

For a node $u$ outside $P$, the symmetric difference of its two gap
labels consists of the nodes of $P$ visited once between the two
visits to $u$, precisely its neighbors in $P$. Thus a node with no
neighbors in $P$ has both visits in one gap. Nodes confined to
different gaps cannot interlace, proving~(1). For~(2), cancel the
common gap label in the two equal symmetric differences.

For (3), both visits to each switched node outside $P$ lie in one
gap by~(1). Within each gap, following the pairings from its first
arc leads to its last arc. The remaining arcs form circuits. Only
switches in $P$ affect how the trails join, as in $(R|_P)*(S\cap P)$.
\end{proof}

\begin{lemma}\label{lem:cactus-summary}
Let $P$ be a part of color $c$ or a colorless part. The circuits of $T$
meeting $P$ restrict to the circuits of $(T_c|_P)*(Y_c\cap P)$.

Each even part meets one circuit and each odd part meets two.
In a colored part the nodes common to both circuits are precisely
its tips. In a root part they include the agreement node.
\end{lemma}
\begin{proof}
By Lemma~\ref{lem:exhausted-fragments}, $\mathcal I_c[P]$ is connected.
No edge of $\mathcal I_c$ joins $P$ to $Y_c\setminus P$ by
Section~\ref{subsec:parts-common-system}. Thus the restriction formula
follows from Lemma~\ref{lem:tour-gaps}(3) with $R=T_c$ and $S=Y_c$.

For the count take $c=0$ on colorless parts. If $P$ is even, then
$Y_0\cap P=\varnothing$, so the restricted tour $T_0|_P$ remains a
single circuit. If $P$ is odd, we switch all of $P$ in the restricted
tour $R\coloneqq T_c|_P$. Deleting the other visits preserves the
cyclic order in $P$, so $\mathcal I(R)=\mathcal I_c[P]$.
Thus $R*P$ has two circuits by Lemmas~\ref{lem:exhausted-fragments}
and~\ref{lem:circuit-kernel}.

Since we switched all of $P$, Corollary~\ref{cor:common-nodes}
identifies the common nodes of the two circuits with the unique
nonempty kernel set of $\mathcal I_c[P]$. By
Lemma~\ref{lem:exhausted-fragments} this set consists of the tips
in a colored part and contains the agreement node in a root part.
\end{proof}

\filbreak
\begin{lemma}\label{lem:noninterlacement}
No two parts interlace on a circuit of $T$.
\end{lemma}
\begin{proof}
Suppose two parts $P,Q$ interlace on a circuit $\alpha$ of $T$.
They must have opposite colors. Otherwise there is a color $c$
such that each part is colorless or of color $c$. Both induce
connected subgraphs of $\mathcal I_c$ by Lemma~\ref{lem:exhausted-fragments},
and no edge of $\mathcal I_c$ joins $Q$ to $P$ or to $Y_c-Q$
by Section~\ref{subsec:parts-common-system}. Thus all visits to $P$ on
$\alpha$ lie in one gap of $Q$ by Lemma~\ref{lem:tour-gaps}(1),(3),
a contradiction.

Choose the interlacing pair and the circuit so that $P$ has minimum
depth in the search forest among all parts that interlace another
part. Let $c$ be the color of $Q$, hence also the color of the tips
of $P$.

\emph{Interlacement on the second circuit.}
Each singleton in $Q$ is a contact set in color $c$. By
Corollary~\ref{lem:exhaustion-parity}, all tips of $P$ have the same
neighbors in $Q$ in $\mathcal I_c$, and the other nodes of $P$ have
none. Since no edge of $\mathcal I_c$ joins $Q$ to $Y_c-Q$,
distinct gaps of $Q$ on $\alpha$ come from distinct gaps of $Q$ in
$T_c$ by Lemma~\ref{lem:tour-gaps}(3).

Every gap of $Q$ on $\alpha$ that visits $P$ must visit a tip of $P$.
Suppose a gap visits $P$ but none of its tips. Let $B$ be the set
of nodes of $P$ visited in this gap.
Both visits to each node of $B$ lie in one gap of $Q$ in $T_c$ by
Lemma~\ref{lem:tour-gaps}(1) and on $\alpha$ by Lemma~\ref{lem:cactus-summary}.
Thus both lie in the chosen gap. All visits to $B$ form one run
in $\alpha|_P$, and another gap visits $P-B$. Hence exactly one
arc enters $B$ in the restrictions of the circuits of $T$ to $P$.
By Lemma~\ref{lem:cactus-summary} these restrictions use the same arcs
as the tour $T_{\bar c}|_P$. All visits to $B$ are therefore consecutive
in that tour, contradicting the connectedness of $\mathcal I_{\bar c}[P]$.

Choose tips $p,p'$ of $P$ in distinct gaps of $Q$ on $\alpha$.
Their other visits lie on the second circuit $\beta$ meeting $P$
by Lemma~\ref{lem:cactus-summary}. Since $p,p'$ have the same neighbors
in $Q$, these visits also lie in distinct gaps of $Q$ in $T_c$
by Lemma~\ref{lem:tour-gaps}(2). A circuit avoiding $Q$ stays in
one such gap by Lemma~\ref{lem:tour-gaps}(3). Thus $\beta$ meets $Q$
and visits $P$ in two distinct gaps of $Q$, so $P,Q$ interlace
on $\beta$ as well.

\emph{A marking from the parent.}
Let $K$ be the parent of $P$. By minimality, $K$ interlaces no part.
Consider either circuit $\alpha$ or $\beta$. If it meets $K$, all
visits to $P$ lie in one gap of $K$, and likewise for $Q$. These
gaps coincide since $P,Q$ interlace on the circuit.

Choose a contact set $H^c$ of the parent fragment as
in~\eqref{eq:parent-marks}. By Lemma~\ref{lem:circulation-kernel},
there is a circulation $y$ with $\Delta_{T_c}(y)=\mathds{1}(H)$.
At each node $v\notin K$, the tour $T_c$ preserves the arc labels.
Switching at $v$ changes the label on both passages precisely when
the two incoming labels differ. By~\eqref{eq:switch-marking}, this
happens exactly when $v$ has an odd number of neighbors in $H$ in
$\mathcal I_c$. For every $v\in Y_c-K$, the singleton $\{v\}^c$ is
a contact set, so exhaustion rules this out. Hence $T=T_c*Y_c$
also preserves labels outside $K$.

It follows that all visits to $P,Q$ on $\alpha$ have the same
incoming label $a$, and all such visits on $\beta$ have the same
incoming label $b$. Each tip of either part is visited once on
each circuit by Lemma~\ref{lem:cactus-summary}. At a tip of $P$,
\eqref{eq:parent-marks} gives $a\ne b$. At a tip of $Q$, exhaustion
gives $a=b$, a contradiction.
\end{proof}

\filbreak
\subsection{Separation by head switches}\label{subsec:head-certificate}

We can separate any nonempty proper segment of the cyclic word of a
circuit by a single head switch. Exchanging the heads of the arcs
entering and leaving the segment closes it into a circuit and joins
the remaining visits into another. In particular, separating a single
visit produces a loop.

A \emph{directed cactus} is a connected union of directed cycles in
which every arc lies on just one cycle and two cycles share at most
one node. We include a single node with no arcs. This is the directed
version of the usual cactus notion~\cite{DKL1976}.

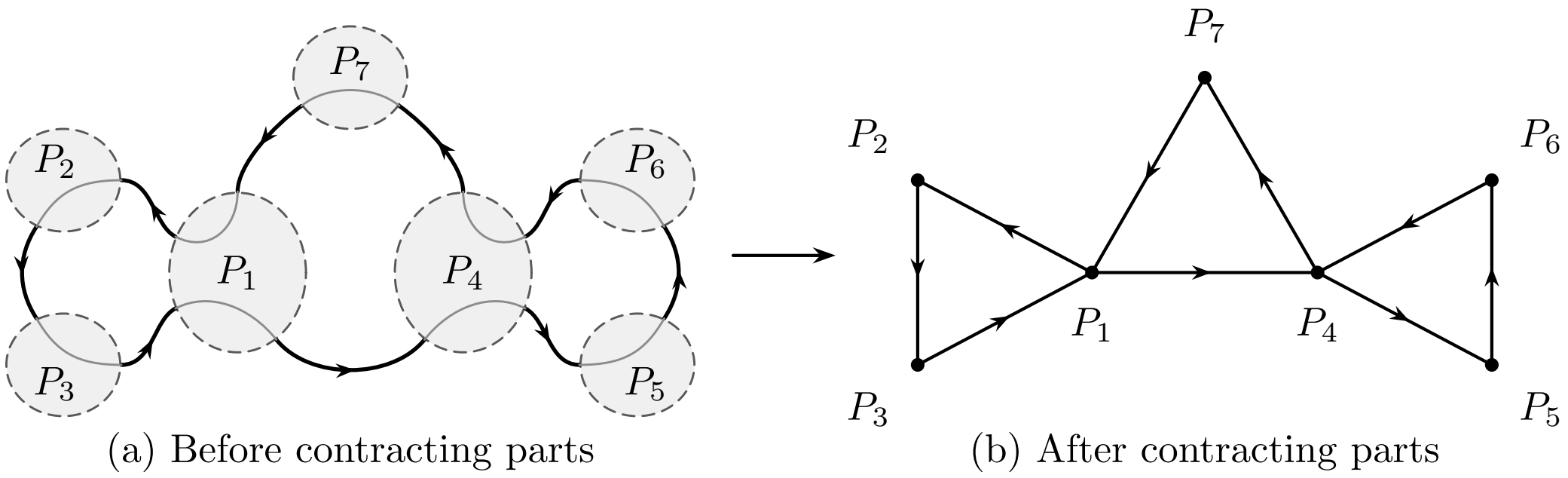
\begin{figure}[!htb]
\centering
\begin{tikzpicture}[font=\small,>=Stealth,line cap=round,line join=round,
  trail/.style={line width=1pt,postaction={decorate},
    decoration={markings,mark=at position .53 with
      {\arrow{Stealth[length=1.7mm,width=1.25mm]}}}},
  inside/.style={black!45,line width=.55pt},
  part/.style={partboundary,ellipse,
    minimum width=10mm,minimum height=9mm,inner sep=0pt},
  junction/.style={part,minimum width=12mm,minimum height=14mm}]
\begin{scope}[scale=.9]
  \node[junction] (p) at (0,0) {};
  \node[junction] (q) at (2.2,0) {};
  \node[part] (l) at (-1.7,.9) {};
  \node[part] (m) at (-1.7,-.9) {};
  \node[part] (r) at (1.1,1.9) {};
  \node[part] (u) at (3.9,.9) {};
  \node[part] (v) at (3.9,-.9) {};
  \draw[trail] (p.150) .. controls (-.82,.46) and (-.83,.90) .. (l.0);
  \draw[trail] (l.240) .. controls (-2.15,.16) and (-2.15,-.16) .. (m.120);
  \draw[trail] (m.0) .. controls (-.83,-.90) and (-.82,-.46) .. (p.210);
  \draw[trail] (p.300) .. controls (.7,-1.05) and (1.5,-1.05) .. (q.240);
  \draw[trail] (q.330) .. controls (3.02,-.46) and (3.03,-.90) .. (v.180);
  \draw[trail] (v.60) .. controls (4.35,-.16) and (4.35,.16) .. (u.300);
  \draw[trail] (u.180) .. controls (3.03,.90) and (3.02,.46) .. (q.30);
  \draw[trail] (q.90) .. controls (2.2,1.05) and (1.85,1.43) .. (r.330);
  \draw[trail] (r.210) .. controls (.35,1.43) and (0,1.05) .. (p.90);
  \draw[inside] (p.90) .. controls (0,.43) and (-.28,.18) .. (p.150);
  \draw[inside] (p.210) .. controls (-.28,-.18) and (.12,-.33) .. (p.300);
  \draw[inside] (q.240) .. controls (2.08,-.33) and (2.48,-.18) .. (q.330);
  \draw[inside] (q.30) .. controls (2.48,.18) and (2.2,.43) .. (q.90);
  \draw[inside] (l.0) .. controls (-1.56,.90) and (-1.77,.78) .. (l.240);
  \draw[inside] (m.120) .. controls (-1.77,-.78) and (-1.56,-.90) .. (m.0);
  \draw[inside] (r.330) .. controls (1.33,1.83) and (.87,1.83) .. (r.210);
  \draw[inside] (u.300) .. controls (3.97,.78) and (3.76,.90) .. (u.180);
  \draw[inside] (v.180) .. controls (3.76,-.90) and (3.97,-.78) .. (v.60);
  \node at (0,0) {$P_1$}; \node at (2.2,0) {$P_4$};
  \node at (-1.78,1.085) {$P_2$}; \node at (-1.78,-1.085) {$P_3$};
  \node at (1.1,2.04) {$P_7$};
  \node at (3.98,1.085) {$P_6$}; \node at (3.98,-1.085) {$P_5$};
  \node at (1.1,-1.75) {(a) Before contracting parts};
\end{scope}
\draw[-{Stealth[length=2mm,width=1.4mm]},thick,black] (4.35,.15)--(5.25,.15);
\begin{scope}[xshift=7.5cm,scale=.9]
  \foreach \name/\x/\y in {p/0/0,q/2.2/0,l/-1.7/.9,m/-1.7/-.9,r/1.1/1.9,u/3.9/.9,v/3.9/-.9}
    \coordinate (\name) at (\x,\y);
  \foreach \i/\j in {p/l,l/m,m/p,p/q,q/v,v/u,u/q,q/r,r/p}
    \draw[trail,line width=.8pt] (\i)--(\j);
  \foreach \name in {p,q,l,m,r,u,v}
    \fill (\name) circle[radius=1.9pt];
  \node[below=5pt] at (p) {$P_1$};
  \node[below=5pt] at (q) {$P_4$};
  \node[above left=3pt] at (l) {$P_2$};
  \node[below left=3pt] at (m) {$P_3$};
  \node[above=5pt] at (r) {$P_7$};
  \node[above right=3pt] at (u) {$P_6$};
  \node[below right=3pt] at (v) {$P_5$};
  \node at (1.1,-1.75) {(b) After contracting parts};
\end{scope}
\end{tikzpicture}
\caption{A circuit with no interlacing parts and the resulting directed cactus.
Thin gray lines show passages within parts. Starting just after $P_7$ and
recording each run once, we read $P_1,P_2,P_3,P_1,P_4,P_5,P_6,P_4,P_7$.
Thus we separate the parts in the order $P_7,P_6,\ldots,P_2$.}
\label{fig:cactus-identification}
\end{figure}

\begin{lemma}\label{lem:separate-cactus-parts}
Let $C$ be a circuit meeting $k$ parts, no two of which interlace
on $C$. Then $k-1$ head switches on its arcs split $C$ into its
restrictions to the $k$ parts. Contracting the parts in the subgraph
traced by $C$ gives a directed cactus (Figure~\ref{fig:cactus-identification}).
\end{lemma}
\begin{proof}
Starting at an arbitrary visit on $C$, list the parts in order of
first appearance. Separate them in reverse order until only the first
part remains.

When we come to a part $P$, the first visit to any other remaining
part $Q$ precedes the first visit to $P$. A visit to $Q$ between two
visits to $P$ would therefore give the forbidden order $Q,P,Q,P$.
Thus all visits to $P$ form one run in the remaining circuit, and a
single head switch separates $C|_P$.

Restoring the parts in order of first appearance builds the contracted
graph from a single node. If the parts immediately before and after
the restored run are distinct, we subdivide an arc. If they coincide,
we attach a directed two-cycle at that part. Both operations preserve
the cactus property.
\end{proof}

\filbreak

\begin{theorem}\label{thm:exhaustion-certificate}
At exhaustion the Euler tours $T_0,T_1$ minimize agreement.
There are sequences $\sigma,\tau$ of head switches, with $\sigma$
a prefix of $\tau$, such that
\begin{align}
 |A|&=3\operatorname{odd}(G_\sigma)+2\operatorname{even}(G_\sigma)
         -2|\sigma|-2,\label{eq:even-odd-certificate}\\
 |A|&=3\operatorname{odd}(G_\tau)-2|\tau|-2.\label{eq:purely-odd-certificate}
\end{align}
\end{theorem}
\begin{proof}
\emph{Separating the parts.}
By Lemmas~\ref{lem:noninterlacement} and~\ref{lem:separate-cactus-parts},
split each circuit of $T$ into its restrictions to the parts it meets.
Let $\sigma$ be the resulting sequence of head switches.

By Lemma~\ref{lem:cactus-summary}, each even part supports one circuit
of $T_\sigma$ and each odd part two circuits sharing a node. Thus the
parts are precisely the components of $G_\sigma$. Let $f,e$ count
the odd and even parts, respectively. Since each head switch splits
one circuit (Lemma~\ref{lem:head-switch}), we have
\[
  c(T)+|\sigma|=c(T_\sigma)=2f+e.
\]
Hence, by Lemma~\ref{lem:common-system-count},
\[
  3f+2e-2|\sigma|-2=2c(T)-f-2=|A|.
\]
This proves~\eqref{eq:even-odd-certificate}. Weak duality
(Lemma~\ref{lem:weak-duality}) gives $\delta(G)\ge |A|$, so
$T_0,T_1$ minimize agreement.

\emph{Splitting the even parts.}
In each even component $P$, choose any node $v$.
Separate its two visits one at a time, each time exchanging the heads
of the arcs entering and leaving the visit in the remaining circuit.
This leaves two loops at $v$ and a single circuit on $P-\{v\}$.
Both components have odd order.

Each split adds two odd components, removes one even component and
uses two head switches. Thus the right-hand side of
\eqref{eq:even-odd-certificate} changes by $3\cdot 2-2-2\cdot 2=0$.
Extending $\sigma$ by these switches for all even components gives
a sequence $\tau$ satisfying~\eqref{eq:purely-odd-certificate}.
\end{proof}

\emph{Example.}
The circuits $\alpha,\beta,\gamma$ in Figure~\ref{fig:common-system-parts}
meet three, two and two parts. Thus $|\sigma|=2+1+1=4$. Two more
switches split $P_4=\{u,v\}$. The five odd components give
$3\cdot5-2\cdot6-2=1=|A|$.

\section*{Proof of Theorem~\ref{thm:main}}

Each breakthrough removes two agreements by Theorem~\ref{thm:breakthrough},
so at most $\lfloor |V|/2\rfloor$ breakthroughs precede exhaustion.
At exhaustion Theorem~\ref{thm:exhaustion-certificate} gives optimal
tours and a sequence $\tau$ attaining the bound of
Lemma~\ref{lem:weak-duality}. This proves~\eqref{eq:directed-minmax}.

Each growth step or contraction uses at least one tipset operation.
Each tipset operation reduces the number of nonempty tipsets by one,
so $2|V|-m$ remain after $m$ tipset operations.
If $U$ is the current set of unreached nodes, each $v\in U$ accounts for
two of these tipsets. Thus Corollary~\ref{cor:representatives} leaves at most
$m+2|U|\le 2|V|$ colored contact sets to consider.
Each has size at most two and a known level, so we can examine all pairs
and select an eligible connection in polynomial time.

At breakthrough, compute the partial augmentations of
Section~\ref{subsec:partial-augmentations} in order of increasing level.
There are at most $2|V|$ records. Each requires a constant number of
set operations on subsets of $V$, so reconstruction takes $O(|V|^2)$
time using indicator vectors.

At exhaustion we obtain the parts and the common transition system
directly from the forest and the tours. A single scan of each circuit
gives the order of first appearance of its parts (Lemma~\ref{lem:separate-cactus-parts}).
Thus the head switches in Theorem~\ref{thm:exhaustion-certificate}
can also be found in polynomial time.

\end{document}